\documentclass[11pt,twoside]{amsart}
\usepackage{fancyhdr}

\usepackage{amsmath}
\usepackage{amssymb, amsthm}
\usepackage{graphicx}
\usepackage[colorlinks,linkcolor=blue,citecolor=blue]{hyperref}
\usepackage{tikz-cd}
\usetikzlibrary{arrows.meta,decorations.markings}

\newif\ifshowprevious
\showpreviousfalse
\usepackage{xcolor}
\definecolor{RevisionGreen}{RGB}{0,128,53}
\newif\ifshowrevisions
\showrevisionstrue
\newcommand{\revcolor}{%
	\ifshowrevisions
	\color{RevisionGreen}%
	\hypersetup{linkcolor=RevisionGreen,citecolor=RevisionGreen}%
	\fi}
\DeclareRobustCommand{\revtext}[1]{%
	\ifmmode\else\leavevmode\fi
	\begingroup\revcolor#1\endgroup}

\DeclareRobustCommand{\prevtext}[1]{%
  \ifshowprevious\revtext{#1}\else
    \ifmmode\else\leavevmode\fi
    \begingroup\color{black}\hypersetup{citecolor=black}#1\endgroup
  \fi}
\numberwithin{equation}{section}
\newtheorem{thm}{Theorem}[section]
\newtheorem{lem}[thm]{Lemma}
\newtheorem{de}[thm]{Definition}
\newtheorem{cor}[thm]{Corollary}
\newtheorem{pro}[thm]{Proposition}
\newtheorem{rmk}[thm]{Remark}

\newcommand{\RZ}{\mathbb{R}/\mathbb{Z}}
\newcommand{\crit}{\operatorname{Crit}}

\newcommand{\bess}{\begin{eqnarray*}}
\newcommand{\eess}{\end{eqnarray*}}
\newcommand{\CC}{\mathbb{\widehat{C}}}
\renewcommand{\a}{\boldsymbol{a}}
\newcommand{\C}{\boldsymbol{C}}

\newcommand{\pii}{\boldsymbol{\pi}}

\renewcommand{\setminus}{-}
\renewcommand{\epsilon}{\varepsilon}

\input xy
\title{Boundary of the central hyperbolic component III: cusps are dense}

\author{Yan Gao}
\address{Yan Gao, School of Mathematical Sciences, Shenzhen University,
  Shenzhen 518061, China}
\email{gyan@szu.edu.cn}

\author{Zhenli Peng}
\address{Zhenli Peng, School of Mathematical Sciences, Zhejiang University,
  Hangzhou, 310058, China}
\email{12335024@zju.edu.cn}

\author{Xiaoguang Wang}
\address{Xiaoguang Wang, School of Mathematical Sciences, Zhejiang University,
  Hangzhou, 310058, China}
\email{wxg688@163.com}

\begin{document}

\begin{abstract}
In this paper, we show that cusps are dense in the boundary of the central hyperbolic
component. This answers a question posed by  McMullen. 
The proof combines rigidity in polynomial dynamics with dimension theory.
%The proof relies on a key observation:
%dynamical rigidity phenomena reduce the topological dimension. This establishes a new
%connection between complex dynamics and dimension theory.
\end{abstract}


%{Primary 37F45; Secondary 37F10, 37F15}

% AMS keywords (used in AMS journals)

\date{\today}

\maketitle
%\tableofcontents
% \subjclass[2020]{Primary 37F45; Secondary 37F10, 37F15}

%{Primary 37F45; Secondary 37F10, 37F15}

% AMS keywords (used in AMS journals)
%\keywords{local connectivity, rigidity, Fatou tree, limb decomposition, puzzle}

\section{Introduction}

% $\boldsymbol{\pi}: Y$

Let $\mathcal P_d$ be the space of degree $d\geq 3$ monic polynomials
$$f_{\a}(z)=a_1z+\cdots+a_{d-1} z^{d-1}+z^d,$$
where $\a=(a_1, \cdots, a_{d-1})\in \mathbb C^{d-1}$. A polynomial $f\in \mathcal P_d$ is
{\it hyperbolic} if the orbit of each critical point tends to $\infty$ or a bounded
attracting cycle. The collection of all hyperbolic polynomials is an open subset of
$\mathcal P_d\cong \mathbb C^{d-1}$, and each component is called a {\it hyperbolic
component}. The hyperbolic component $\mathcal H_d$ containing $z^d$ is called the {\it
central hyperbolic component} (or {\it principal hyperbolic domain}, {\it main hyperbolic
component} in  {the} literature).

Among all hyperbolic components, the central hyperbolic component $\mathcal H_d$ is of
fundamental importance in holomorphic dynamics. While the maps in $\mathcal H_d$ have the
simplest dynamical behavior, their bifurcations on the boundary $\partial \mathcal H_d$
exhibit abundant variety. Viewing each map $f\in \mathcal H_d$ as the `mating' of $z^d$ and
a Blaschke product, McMullen \cite{Mc94b} discovers analogies between $\partial\mathcal H_d$
and the geometric boundary of the Teichm\"uller space. Problems and conjectures on
$\partial \mathcal H_d$ are posed in \cite{Mc94b}. Besides these analogies, understanding
$\partial \mathcal H_d$ is a foundational %fundamental
step to understand the boundaries of other hyperbolic components as well as the bifurcation
locus.
% combinatorics and bifurcations of the holomorphic dynamics.

Milnor \cite{Mil12} proved that 
$\mathcal H_d$ is a topological cell; DeMarco \cite{De01} showed that it is a domain of holomorphy.
Petersen and Tan
\cite{PT09} construct an analytic coordinate for $\mathcal H_3$  that extends to a large
part of $\partial \mathcal H_3$. Blokh, Oversteegen, Ptacek and Timorin
\cite{BOPT14,BOPT16,BOPT18}   studied the dynamics of maps
in the closure of $\mathcal H_d$,
particularly in the cubic case.  Luo \cite{Luo24} classifies the
geometrically finite polynomials on $\partial \mathcal H_d$. Recently, Gao, X. Wang and Y. Wang \cite{GWW25} proved that the locally connected part of $\partial \mathcal H_d$ has full
Hausdorff dimension $2d-2$.

The boundary $\partial \mathcal H_d$  admits a decomposition into a {\it regular} part
$\partial_{\rm reg} {\mathcal H_d}$ and a {\it singular} part
$\partial_{\rm sing} {\mathcal H_d}$:
$$
  \partial_{\rm reg} {\mathcal H_d}=\{f\in \partial \mathcal H_d:  |f'(0)|<1\},
  \ \partial_{\rm sing} {\mathcal H_d}=\{f\in \partial \mathcal H_d:  |f'(0)|=1\}.
$$

In \cite{CWY25}, Cao, Wang and Yin proved that for all $f\in \partial_{\rm reg} {\mathcal H_d}$, the Julia set $J(f)$ is   locally connected. Furthermore,  a rigidity theorem for maps in the regular part is established.   This  rigidity theorem  is applied in the sequel \cite{CWY26} to study the boundary extension problem for  two parameterizations of  $\mathcal H_d$ by   Blaschke products of Milnor's form and McMullen's form.  A necessary and sufficient condition for regular divisors that admit boundary extension is completely characterized therein.

 In this paper, as a continuation of  \cite{CWY25} and \cite{CWY26},   we study the distribution of cusps on $\partial\mathcal H_d$.
Recall that a rational map $f$ is {\it geometrically finite} if the critical points in the
Julia set $J(f)$ have finite orbits. A {\it cusp} is a geometrically finite map with
parabolic cycles. Based on his celebrated work \cite{Mc91} and the analogies between
rational maps and Teichm\"uller theory, McMullen posed the following

\vspace{5pt}
\noindent{\bf Question 1.1} \emph{Are cusps dense in $\partial \mathcal H_d$?}
\vspace{5pt}

% \begin{conj} [\cite{Mc94b}] \label{conj} Cusps are dense in $\partial \mathcal H_d$.
% \end{conj}

In \cite{Mc94b}, McMullen conjectured that cusps are dense in {the boundary of} the central
hyperbolic component of the one-parameter cubic family $f_a(z)=az^{2}+z^3$. This conjecture
is proved by Faught \cite{F92} and Roesch \cite{R}. In fact, Roesch considered general
$d\geq 3$ and showed that the intersection of $\partial \mathcal H_d$ with the slice
$(f_a(z)=az^{d-1}+z^d)_{a\in \mathbb C}$ is a Jordan curve, and hence cusps are dense in
this part of the boundary.  For settings beyond slices, Cao, Wang and Yin \cite{CWY26} showed that cusps are dense in a full-Hausdorff-dimensional subset of  $\partial \mathcal H_d$, giving a partial answer to Question 1.1.

In this paper, building on previous work \cite{CWY25,CWY26} and  dimension theory, we
give a complete answer to Question 1.1.

\begin{thm} \label{cusp-main}
For all $d\geq3$, cusps are dense in $\partial \mathcal H_d$.
\end{thm}

Our proof of Theorem \ref{cusp-main} connects polynomial dynamics with dimension theory.  
%The key point in the proof is that {\it dynamical rigidity reduces the topological dimension.}   
The proof can be summarized in one sentence: {\it  if the cusps are not dense, then dynamical rigidity would lead to a contradiction in topological dimension.}

The structure of the paper is as follows.

  \S \ref{bm}  provides some background material: the Teichm\"uller space of rational maps and the definition and basic properties of topological dimension.
In \S \ref{reduction},  we show that the main theorem can be reduced to the regular case  by a dimension argument.

To study the regular boundary   $\partial_{\rm reg} {\mathcal H_d}$, we recall its exotic fibre bundle decomposition in \S \ref{efb}. The key fact is that  $\partial_{\rm reg} {\mathcal H_d}$ is an exotic fibre bundle over the regular boundary of McMullen's   compactification  of  degree-$d$ Blaschke products. This part provides the foundation for further discussion.

 To apply dimension theory to the study of $\partial_{\rm reg} {\mathcal H_d}$,  we need to construct a continuous mapping from  a suitable subset of $\partial_{\rm reg}\mathcal H_d$ to some standard topological space.  In \S \ref{sec:crit} we construct such a  mapping $\Phi$  and study two of its properties: rigidity of fibers and a dimension bound for images.

Based on dimension theory and \S\ref{sec:crit}, we prove in
  \S \ref{sec:density} that a typical boundary stratum $\mathcal Z\subseteq \partial_{\rm reg}\mathcal H_d$ is dense in  $\partial_{\rm reg}\mathcal H_d$.

In \S \ref{proof-main}, we prove the main theorem based on  \S \ref{sec:crit},  \S \ref{sec:density} and   dimension theory.

Appendix \S \ref{app:dimension} collects the facts in dimension theory used in this paper.

\vspace{5pt}
\noindent\textbf{Acknowledgments.} The authors thank Curt McMullen for bringing the question
to our attention in 2013.

The research is supported by National Key R\&D Program of China (Grants No. 2021YFA1003200 and No. 2021YFA1003202),  National Natural Science Foundation of China (Grants No. 12131016, No. 12331004 and No. 12671097).

%The research is supported by National Key R\&D Program of China (Grants No. 2021YFA1003200
%and No. 2021YFA1003202), National Natural Science Foundation of China (Grants No. 12131016
%and No. 12331004), and the Fundamental Research Funds for the Central Universities
%2024FZZX02-01-01.

\section{Background materials}\label{bm}

Throughout the paper we adopt the following notations:

\begin{itemize}
  \item $\mathbb C$ and $\CC$: the complex plane and the Riemann sphere

  \item $\mathbb N$ and $\mathbb Z$: the set of natural numbers $0,1,2,\cdots$ and the set
    of integers

  \item $\mathbb D(a,r)=\{z\in \mathbb C; |z-a|<r\}$, $\mathbb D=\mathbb D(0,1)$

  \item ${\rm dim}_\mathbb{C}$: the complex dimension

  \item ${\rm dim}$: the topological dimension

  \item $\C$: the set of all cusps $f\in \partial \mathcal H_d$.

 % \item $\P$: the set of all maps $f\in \partial \mathcal H_d$ having parabolic points

  \item A sequence of maps $(f_n)_n$ {\it converges} to $f$ in a domain $\Omega$ means that
    $f_n$ \textbf{converges locally and uniformly} to $f$ in $\Omega$.
\end{itemize}

% \vspace{5pt}
\noindent \textbf{Teichm\"uller space of a rational map.} Let
$f : \widehat{\mathbb{C}} \to \widehat{\mathbb{C}}$ be a rational map with $\deg(f) \ge 2$.
% Let $C(f)$ be its critical set and
%$P(f)=\overline{\bigcup_{n\geq 1} f^n(C(f))}$ be its Julia set.

%\quad The \textbf{grand orbit} of a point $z$ is defined to be
%$$
%\{z' \in \widehat{\mathbb{C}} \mid \exists n, m \in \mathbb{N} \text{ such that } f^n(z') = f^m(z)\} \,.
%$$

%\quad The \textbf{extended Julia set}, denoted by $\widehat{\mathcal{J}}_f$, is the closure of the grand orbits of all periodic points and all critical points. We always have
%$$
%\mathcal{P}_f \cup \mathcal{J}_f \subseteqeq \widehat{\mathcal{J}}_f \,.
%$$

Let $\mathrm{QC}(f)$  {be} the group of quasiconformal automorphisms of $\widehat{\mathbb{C}}$
which commute with $f$. Let $\mathrm{QC}_0(f) \subseteq \mathrm{QC}(f)$  {be} the normal subgroup
consisting of those quasiconformal automorphisms  {$h$} which are isotopic to the identity in the following sense: there is a family $(h_t)_{t \in [0, 1]}$  with $h_0 = \mathrm{id}$,
$h_1 = h$ such that {the maps $h_t$ are uniformly} quasiconformal,
$h_t \circ f = f \circ h_t$, and $(t, z) \mapsto (t, h_t(z))$ is a homeomorphism from
$[0, 1] \times \widehat{\mathbb{C}}$ onto itself. Note that $h_t$ must be the identity on
the set of periodic points as well as on the postcritical set of $f$ for all $t \in [0, 1]$.
Consequently $h_t$ is the identity on  the closure of the grand
orbits of the critical and periodic points.

\textit{The Teichm\"uller space $T(f)$ of $f$} is the set of equivalence classes of pairs
$(g, \psi)$ such that $g$ is a rational map, $\psi$ is a quasiconformal conjugacy between
$f$ and $g$ (i.e. $\psi \circ f = g \circ \psi$), and $(g_1, \psi_1) \sim (g_2, \psi_2)$ if
there is a M\"obius map $\alpha$ such that $g_1 = \alpha \circ g_2 \circ \alpha^{-1}$ and
$\alpha \circ \psi_2 = \psi_1 \circ h$ with $h \in \mathrm{QC}_0(f)$.

 {The following theorem is due to McMullen and Sullivan~\cite{McS}.}

\begin{thm} \label{ms}
The space  $T(f)$ is canonically isomorphic to a connected finite-dimensional complex
manifold, which is the product of a polydisk and the traditional Teichm\"uller spaces
associated to punctured tori and punctured spheres. Moreover,
$${\rm dim}_{\mathbb C} T(f)= n_{AC} + n_{HR} + n_{LF} - n_P,$$
where
\begin{itemize}
  \item $n_{AC}$ is the number of {foliated equivalence classes}\footnote{Two such points are equivalent if the closures of their grand orbits
  	agree.} of acyclic critical points in
    the Fatou set,
  \item $n_{HR}$ is the number of cycles of Herman rings,
  \item $n_{LF}$ is the number of ergodic line fields on the Julia set, and
  \item $n_{P}$ is the number of {cycles of parabolic Fatou components}.
\end{itemize}
\end{thm}

Applying Theorem \ref{ms} to our situation, we have

\begin{pro} \label{dim}
Let $f\in \partial_{\rm reg} {\mathcal H_d}$, or let
$f\in \partial_{\rm sing} {\mathcal H_d}$ with $f'(0)=e^{2\pi ip/q}$, then
$${\rm dim}_{\mathbb C} T(f)=n_{AC}-n_P.$$
\end{pro}

\begin{proof}
As a polynomial, $f$ has no Herman rings.  For regular $f$, the absence of invariant line
fields on $J(f)$ follows from \cite[Theorem~1.3 and Proposition~7.2]{CWY25}. When $0$ is
parabolic, the maximal Fatou tree still equals $K(f)$ by \cite[Remark~1.2 and \S6.4]{CWY25},
and the proof of \cite[Proposition~7.2]{CWY25} applies to this case, thus we also have $n_{LF}=0$. The dimension formula in Theorem \ref{ms}
reduces to ${\rm dim}_{\mathbb C} T(f)=n_{AC}-n_P$.
\end{proof}

\noindent \textbf{Topological dimension.}  We recall the definition of the topological dimension following \cite[\S 1.6]{E78}.

Let \(X\) be a set and \(\mathcal{A}\) a non-empty family of  {non-empty} subsets of \(X\).
	 By the \textit{order} of the family \(\mathcal{A}\) we mean the largest integer \(n\geq 0\) such that  \(\mathcal{A}\) contains \(n+1\) sets with a non-empty intersection; if no such integer exists, we say that   \(\mathcal{A}\) has order \(\infty\). The order of   \(\mathcal{A}\) is denoted by \(\operatorname{ord}\mathcal{A}\). 
	 % We adopt the convention that  a family of order \(-1\) consists of the empty set alone.

Thus, if the order of a family \(\mathcal{A}=\{A_s\}_{s\in S}\) equals \(n\), then for each \(n+2\) distinct indices \(s_1,s_2,\dots,s_{n+2}\in S\) we have \(A_{s_1}\cap A_{s_2}\cap\dots\cap A_{s_{n+2}}=\varnothing\). In particular, a family of order \(0\) consists of pairwise disjoint non-empty sets.

A cover \(\mathcal{B}\) is a \textit{refinement} of another cover \(\mathcal{A}\) of the same space, in other words \(\mathcal{B}\) \textit{refines} \(\mathcal{A}\), if for every \(B\in\mathcal{B}\) there exists an \(A\in\mathcal{A}\) such that \(B\subseteq A\). Clearly, every subcover \(\mathcal{A}_0\) of \(\mathcal{A}\) is a refinement of \(\mathcal{A}\).

To every non-empty  normal space \(X\) one assigns the \textit{covering dimension} of \(X\), denoted by \(\dim X\), which is an integer in $\mathbb N\cup \{\infty\}$  as follows:
 for  $n\in\mathbb N$, we write $\dim X\leq n$ if
every finite open cover of $X$ has a finite open refinement of order at
most $n$. We define $\dim X$ to be the least such $n$, or $\infty$ if
no such $n$ exists.   The  covering dimension is also called the  {\it topological dimension}.  It is a topological invariant.   It is worth noting that for every integer $n\geq1$,  we have $\dim\mathbb R^n=n$ {\cite[Theorem~1.8.2]{E78}}. 

 We shall use the following two facts shortly.

\begin{lem}[{\cite[Lemma~1.8.18]{E78}}]\label{lem:dim-opposite-faces}
	Let $A,B$ be a pair of opposite faces of the $n$-cube $I^n=[0,1]^n$
	and let $M\subseteq I^n\setminus(A\cup B)$. If $M$ meets every compact
	connected set $C$ with $A\cup B\subseteq C\subseteq I^n$, then
	$\dim M\geq n-1$.
\end{lem}

\begin{thm}[{\cite[Theorem~1.8.10]{E78}}]\label{thm:dim-interior}
	Let $A\subseteq\mathbb R^n$. Then $\dim A=n$ if and only if
	the interior of $A$ in $\mathbb R^n$ is non-empty.
\end{thm}

\begin{pro} \label{dim-lower}
For any open set $W$ such that $W\cap \partial \mathcal H_d\neq \emptyset$, we have
$${\rm dim} (W\cap \partial \mathcal H_d)=2d-3.$$
\end{pro}

\begin{proof}
Let $\mathcal C_d$ be the connectedness locus and $\mathcal P_d^{\mathrm{st}}$ the
$J$-stable locus in $\mathcal P_d$. By \cite[Theorem~1.1 and Example~6.2]{De01},
$\mathcal P_d^{\mathrm{st}}\cap\mathcal C_d=\operatorname{int}\mathcal C_d.$ By
\cite[Theorem~4.4]{Mc94}, the hyperbolic locus is both open and closed in
$\mathcal P_d^{\mathrm{st}}$, so every hyperbolic component is a component of
$\mathcal P_d^{\mathrm{st}}$. Since $\mathcal H_d\subseteq\mathcal C_d$, it follows that
$\mathcal H_d$ is a component of $\operatorname{int}\mathcal C_d$. Hence
$\partial\mathcal H_d\subseteq\partial\mathcal C_d.$

Choose an open ball $B\subseteq W$ centered at a point of $\partial\mathcal H_d$. Then $B$
meets both $\mathcal H_d$ and $\mathcal P_d\setminus\mathcal C_d$. Thus we may choose a
closed rectangular box $R\subseteq B$ with one face in $\mathcal H_d$ and the opposite face in
$\mathcal P_d\setminus\mathcal C_d$. Since $R\cap\partial\mathcal H_d$ separates these faces
in $R$, Lemma \ref{lem:dim-opposite-faces} gives
$$\dim(W\cap\partial\mathcal H_d) \ge \dim(R\cap\partial\mathcal H_d) \ge 2d-3.$$
On the other hand, $\partial \mathcal H_d$ has no interior in $\mathcal P_d$.   By  Theorem \ref{thm:dim-interior}, $\dim(W\cap\partial\mathcal H_d)<2d-2$. Hence  $\dim(W\cap\partial\mathcal H_d)=2d-3$.
\end{proof}

Further facts on dimension theory used in this paper are given in the appendix.

\section{Reduction to the regular case}\label{reduction}

In this section, we show {that} cusps are {dense} in
$\partial\mathcal H_d\backslash\overline{\partial_{\rm reg}\mathcal H_d}$,  {which reduces} the
main theorem to the regular case. Recall that $\C$ is the set of all cusps $f\in \partial \mathcal H_d$.

\begin{thm} \label{regular}
For all $d\geq3$,
$\partial {\mathcal H_d}=\overline{\partial_{\rm reg} {\mathcal H_d}}\cup \overline{\C}$.
\end{thm}

\begin{proof}
To simplify notation, we may identify $f_{\a}$ with its parameter $\a$.

%We assume, by the contrary that $\overline{\partial_{\rm reg} {\mathcal H_d}}\neq \partial {\mathcal H_d}$. Then
If $\partial {\mathcal H_d}=\overline{\partial_{\rm reg} {\mathcal H_d}}$, there is nothing
to prove. Otherwise,
$\partial {\mathcal H_d}\backslash\overline{\partial_{\rm reg} {\mathcal H_d}}$ is a
non-empty open subset of $\partial {\mathcal H_d}$. Let
$\a=(a_1, \a')\in \partial {\mathcal H_d}\backslash\overline{\partial_{\rm reg} {\mathcal H_d}}$.
We can find a disk neighborhood $\Delta\subseteq \mathbb C$ of $a_1$ and a poly-disk
neighborhood $W\subseteq \mathbb C^{d-2}$ of $\a'$, such that $D=\Delta\times W$ is disjoint
from $\overline{\partial_{\rm reg} {\mathcal H_d}}$. Then
$$\emptyset\neq D\cap \mathcal H_d\subseteq (\Delta\cap \mathbb D)\times W.$$
Note that $(\Delta\cap \mathbb D)\times W$ is open and connected, and is disjoint from
$\partial \mathcal H_d$; hence $(\Delta\cap \mathbb D)\times W$ lies in a connected
component of $\mathbb C^{d-1}\backslash \partial\mathcal H_{\prevtext{d}}$. Since
$(\Delta\cap \mathbb D)\times W$ intersects $\mathcal H_d$, and $\mathcal H_d$ is a
connected component of $\mathbb C^{d-1}\backslash\partial \mathcal H_d$, we conclude that
$(\Delta\cap \mathbb D)\times W\subseteq \mathcal H_d$. It follows that
$$(\Delta\cap \partial \mathbb D)\times W\subseteq \partial\mathcal H_d.$$

For each $\lambda=e^{2\pi ip/q}\in \Delta\cap \partial \mathbb D$, the set
$X_{\lambda}=\{\lambda\}\times W$ has complex dimension $d-2$. Let
$X^{\mathrm{qc}}_\lambda \subseteq X_\lambda$ be the set of quasiconformally stable
parameters. That is, $\alpha \in X^{\mathrm{qc}}_\lambda$ if and only if there is a
neighborhood $U\subseteq X_\lambda$ of $\alpha$ such that $f_\alpha$ and $f_\beta$ are
quasiconformally conjugate for all $\beta \in U$. By \cite[Theorem 7.1]{McS},
$X^{\mathrm{qc}}_\lambda$ is open and dense in $X_\lambda$. Therefore for any
$f\in X^{\mathrm{qc}}_\lambda$,
$${\rm dim}_{\mathbb C} T(f)\geq {\rm dim}_{\mathbb C} (X_\lambda)=d-2.$$

On the other hand, since $f$ has a parabolic point at $0$, by Proposition \ref{dim}\prevtext{,}
$${\rm dim}_{\mathbb C} T(f)=n_{AC}-n_P\leq (d-1)-1=d-2.$$
Therefore ${\rm dim}_{\mathbb C}T(f)=d-2$ and $n_{AC}=d-1$, $n_P=1$. In particular, this
implies that all critical points {of} $f$ are in the Fatou set. Hence $f$ is a cusp. It
follows that $X^{\mathrm{qc}}_\lambda\subseteq \C$. Since the numbers of the form
$e^{2\pi ip/q}$ are dense in $\Delta\cap \partial \mathbb D$, we conclude that cusps are
dense in $(\Delta\cap \partial \mathbb D)\times W$.
\end{proof}

\section{Exotic fibre bundle decomposition}\label{efb}

In this section, we review  the exotic fibre bundle decomposition for $\partial_{\rm reg}\mathcal H_d$, following \cite{CWY26}.  It provides the foundation for  the next section. 

An {\it integral divisor} $D$ on a planar  set $X\subseteq \mathbb C$ is a formal sum
$$D=\sum_{q\in X} \nu(q) \cdot q,$$
where $\nu: X\rightarrow \mathbb N$ is a map, $\nu(q)\neq 0$ for only finitely many $q\in X$.
The {\it support} of   $D$, denoted by ${\rm supp}(D)$, is the finite set $\{q\in X; \nu(q)\neq 0\}$.   The {\it degree} of an integral divisor $D$ is defined by 
${\rm deg}(D)=\sum_{q\in X} \nu(q)$.

Let  ${\rm Div}_e(X)$ denote the set of all integral divisors on $X$ of degree $e\geq 1$.   It inherits a quotient topology from the quotient map $X^e\rightarrow {\rm Div}_e(X)$, which sends an ordered 
 $e$-tuple $(z_1, \cdots, z_e)\in X^e$ to $D=\sum_{1\leq k\leq e} 1 \cdot z_k$.  
 A homeomorphism $h: X\rightarrow Y$ between two    planar sets  induces a 
 pull-back  
 $$h^*: {\rm Div}_e(Y)\rightarrow {\rm Div}_e(X), \  h^*(S)=\sum_{q\in  S} 1\cdot h^{-1}(q), \ \forall S \in{\rm Div}_e(Y),$$
 where the summation is taken with multiplicities\footnote{
 	In this paper,  a divisor $D$ can be viewed as a `weighted' set,  thus the sum $\sum_{a\in D} $ or product $\prod_{a\in D}$ are taken  counting multiplicities. 
 	For example,  $\sum_{q\in  S} 1\cdot h^{-1}(q)$ can be understood as $\sum_{q\in {\rm supp}(S)} \nu(q)\cdot h^{-1}(q)$ if we write $S$ in the form  $\sum_{q\in {\rm supp}(S)} \nu(q)\cdot q.$}.
 
 For a polynomial $f\in \mathcal P_d$,  let $J(f), K(f), F(f)$ denote the Julia set, the filled Julia set and the Fatou set, respectively.
 %of a rational map $f$. 
 Each component of $F(f)$ is called a {\it Fatou component}.  The Fatou  component   containing   $a\in F(f)$ is denoted by $U_f(a)$.  
 
 Let $\mathcal C_d=\{f\in \mathcal P_d; J(f) \text{ is  connected}\}$ be the connectedness  locus.  It's known that $\mathcal C_d$ is compact and connected (see  \cite{DH,DeMP}).
 % consisting of polynomials $f\in \mathcal P_d$ with connected Julia set $J(f)$.
 %	Let $f\in\mathcal{P}_d$ be a polynomial with connected Julia set. 
 For any $f\in\mathcal{C}_d$, 
 there is a unique conformal map   $\psi_{f,\infty}:\mathbb{C}\setminus K(f)\rightarrow\mathbb{C}\setminus \overline{\mathbb{D}}$   tangent to the identity at $\infty$ and satisfying that $\psi_{f,\infty}(f(z))=\psi_{f,\infty}(z)^d$  \cite[\S 9]{Mil06}. This $\psi_{f,\infty}$ is called the {\it B\"ottcher map} of $f$ at $\infty$.  For each  $\theta\in\mathbb{R/Z}$, the \emph{external ray} $R_f(\theta)$ is defined by $R_f(\theta) = \psi_{f,\infty}^{-1}((1,\infty)e^{2\pi i\theta})$.  
 We say $R_f(\theta)$ {\it lands } at $a\in J(f)$ if $\lim_{r\rightarrow 1^+} \psi_{f,\infty}^{-1}(re^{2\pi i\theta})=a$. 
 Let $U$ be a pre-attracting or pre-parabolic bounded Fatou component of $f$. It is known from \cite{RY22} that $\partial U$ is a Jordan curve and  $K(f)$ admits  a   limb decomposition 
 $$K(f)=U \bigsqcup \bigsqcup_{x\in \partial U} L_{U, x},$$  
 	where $L_{U, x}$ is a connected compact set and 
 $L_{U, x}\cap\overline{U}=\{x\}$   for each  $x\in \partial U$.  For each $y\in K(f)\setminus U$, there is a unique point $x=x(y)\in \partial U$ so that $y\in L_{U, x}$.  This induces  a natural projection
 \begin{equation} \label{proj-u}
 	\sigma_U: K(f)\setminus U\rightarrow\partial U, \ 
  	y\mapsto x(y),
 \end{equation}
 which  is continuous.

Let $\mathcal B_d$ be the space of Blaschke products of degree $d$, with $0,1$ as fixed
points. Each $B\in \mathcal B_d$ takes the form
$$
  B(z)=z\Bigg(\prod_{k=1}^{d-1}\frac{z-a_k}{1-\overline{a_k}z}\Bigg)
        \Bigg(\prod_{k=1}^{d-1}\frac{1-\overline{a_k}}{1- {a_k}}\Bigg),
  \ a_1, \cdots, a_{d-1}\in \mathbb D.
$$
Milnor \cite{Mil12} shows that there is a   homeomorphism
$\Psi:\mathcal H_d\rightarrow \mathcal B_d$, defined as follows: for each
$f\in \mathcal H_d$, since the Fatou  {component} $U_f(0)$ containing $0$ is a Jordan disk,
% with a marked fixed point
there is a unique Riemann mapping $\psi_f: U_{f}(0)\rightarrow \mathbb D$ normalized as
$\psi_f(0)=0$ and $\psi_f(\nu_f)=1$, where $\nu_f\in \partial U_{f}(0)$ is the landing point
of the $0$-external ray.
%Then $B_f=\phi_f\circ f\circ \phi_f^{-1}\in \mathcal B_d$
The map $\Psi$ is defined as $\Psi(f)=\psi_f\circ f\circ \psi_f^{-1}$.

Let ${\mathfrak B_d}$ be the space of Blaschke products of the form
$$
  B_{\boldsymbol{a}}(z)=z \prod_{k=1}^{d-1}\frac{z-a_k}{1-\overline{a_k}z},
  \ a_1, \cdots, a_{d-1}\in \mathbb D.
$$
Each $B_{{\boldsymbol{a}}}$ is uniquely determined by the divisor
${\boldsymbol{a}}=\sum_{k} 1\cdot a_k\in {\rm Div}_{d-1}(\mathbb D)$, and vice versa. So, in
what follows, we may identify ${\mathfrak B_d}$ with ${\rm Div}_{d-1}(\mathbb D)$.
%So in our discussion, we may identify ${\mathfrak B_d}$ and ${\rm Div}_{d-1}(\mathbb D)$.

McMullen \cite[\S 3]{Mc09a} gave an algebraic compactification
$\overline{{\mathfrak B_d}}={\rm Div}_{d-1}(\overline{\mathbb D})$ by identifying each
${\boldsymbol{a}}=\sum_{k} 1\cdot a_k\in {\rm Div}_{d-1}(\overline{\mathbb D})$ with a pair
$(B_{\boldsymbol{a}}, {S_{\boldsymbol{a}}})$, where
$$
  B_{\boldsymbol{a}}=z\prod_{|a_k|<1}\Big(\frac{z-a_k}{1-\overline{a_k}z}\Big)
    \cdot \prod_{|a_k|=1}(-a_k),
  \ S_{\boldsymbol{a}}=\sum_{|a_k|=1}1\cdot a_k.
$$
This algebraic completion of ${\mathfrak B_d}$ agrees with its closure in the compactification  $\overline{{\rm Rat}_d}\cong \mathbb{P}^{2d+1}$ of the space of  degree $d$ rational maps in \cite[\S 1]{De05}.

% Note that as sets of divisors, ${\mathfrak{N}}_\epsilon({\boldsymbol{a}})$ is the same set as ${{N}}_\epsilon({\boldsymbol{a}})$ defined in \S \ref{Blaschke}.
%Note that, as sets of divisors, $\mathfrak{N}_\epsilon(\boldsymbol{a})$ is identical to $N_\epsilon(\boldsymbol{a})$ defined in \S \ref{Blaschke},
%but when viewed as sets of Blaschke products, ${\mathfrak{N}}_\epsilon({\boldsymbol{a}})$ is different from ${{N}}_\epsilon({\boldsymbol{a}})$.
% That is why we use ${\mathfrak{N}}_\epsilon({\boldsymbol{a}})$ here rather than ${{N}}_\epsilon({\boldsymbol{a}})$ as neighborhood.

The {\it regular} part and {\it singular} part of the boundary $\partial \mathfrak B_d$ are
defined by
\bess
  &\partial_{{\rm reg}} {\mathfrak B_d}=\{(B_{\boldsymbol{a}}, {S_{\boldsymbol{a}}})
    \in \partial {\mathfrak B_d}:  {\rm deg}(B_{\boldsymbol{a}})\geq 2\},&\\
  &\partial_{{\rm sing}} {\mathfrak B_d}=\{(B_{\boldsymbol{a}}, {S_{\boldsymbol{a}}})
    \in \partial {\mathfrak B_d}:  {\rm deg}(B_{\boldsymbol{a}})=1\}.&
\eess

By \cite[Lemmas 9.2 and 9.3]{CWY26},  there is a unique continuous marking of the fixed point
$\rho: {\mathfrak B_d}\rightarrow \partial \mathbb D$ such that
$$
\rho({\boldsymbol{0}})=1;
\ B_{\boldsymbol{a}}(\rho({\boldsymbol{a}}))=\rho({\boldsymbol{a}}),
\ \forall \boldsymbol{a}\in {\mathfrak B_d}.
$$
It admits a continuous extension
$\rho: {\mathfrak B_d}\sqcup\partial_{{\rm reg}} {\mathfrak B_d} \rightarrow \partial \mathbb D$.

For  $\boldsymbol a\in
 {\mathfrak B_d\cup\partial_{\rm reg}\mathfrak B_d}$, let
$R_{\boldsymbol{a}}(w)=\rho(\boldsymbol{a})\cdot w$. By \cite[Lemma 9.4]{CWY26},
$$
  \mathfrak{J}: {\mathfrak B_d} \rightarrow \mathcal B_d,
  \ B_{\boldsymbol{a}}\mapsto
    R_{\boldsymbol{a}}^{-1}\circ B_{\boldsymbol{a}}\circ R_{\boldsymbol{a}}
$$
is a homeomorphism. Hence the map
$$\mathfrak H=\Psi^{-1}\circ \mathfrak{J}: {\mathfrak B_d}\rightarrow \mathcal H_d$$
is a homeomorphism. This allows us to define the $\mathfrak H$-impression for
$\boldsymbol{a}\in \partial {\mathfrak B_d}$:
$$
  I_{\mathfrak{H}}({\boldsymbol{a}})=\bigcap_{\epsilon>0}
    \overline{\mathfrak{H}({\mathfrak{N}_{\epsilon}(\boldsymbol{a})})},  \text{ where } {\mathfrak{N}}_\epsilon({\boldsymbol{a}})=\Big\{\sum_{k=1}^{d-1} 1\cdot b_k: 
    \ b_k\in \mathbb D(a_k, \epsilon)\cap \mathbb D, \ \forall k
    \Big\}.$$
%where 
%$\displaystyle
%{\mathfrak{N}}_\epsilon({\boldsymbol{a}})=\Big\{\sum_{k=1}^{d-1} 1\cdot b_k: 
%\ b_k\in \mathbb D(a_k, \epsilon)\cap \mathbb D, \ 1\leq k\leq d-1
%\Big\}$.

 It is clear that  $I_{\mathfrak{H}}({\boldsymbol{a}})$ is a connected and compact set in $\partial\mathcal H_d$,  consisting of all maps $f\in \partial \mathcal H_d$ for which there  exists  a sequence $({\boldsymbol{a}}_n)_n$ in $\mathfrak B_d$ such that ${\boldsymbol{a}}_n\rightarrow {\boldsymbol{a}}$ and $\mathfrak{H}({\boldsymbol{a}}_n)\rightarrow f$.

It is worth observing that
\begin{equation} \label{union}
  \partial \mathcal H_d=\bigcup_{{\boldsymbol{a}}\in \partial {\mathfrak B_d}}
    I_{\mathfrak{H}}({\boldsymbol{a}}),
  \ \partial_{*} \mathcal H_d=\bigcup_{{\boldsymbol{a}}\in \partial_* {\mathfrak B_d}}
    I_{\mathfrak{H}}({\boldsymbol{a}}),
  \ *\in\{\rm reg, sing\}.
\end{equation}

For each $f\in \mathcal H_d\cup \partial_{\rm reg} \mathcal H_d$, recall that $\nu_f$ denotes the landing point of  the external ray $R_f(0)$.  Let
$\phi_{f}: (\mathbb D, 0) \rightarrow (U_{f}(0), 0)$ be the unique conformal map with
$\phi_f(1)=\sigma_{U_f(0)}(\nu_f)$, where $\sigma_{U_f(0)}$ is given by \eqref{proj-u}. 
% when
%$f\in \mathcal H_d$, and $b_f$ is  the root point of the limb containing $\nu_f$ when
%$f\in \partial_{\rm reg}\mathcal H_d$. 
Since
$\mathfrak H: {\mathfrak B_d}\rightarrow \mathcal H_d$ is a parameterization, for each
$f\in \mathcal H_d$, there   exists a unique $\boldsymbol{a}\in {\mathfrak B_d}$ such that
$f=\mathfrak H(\boldsymbol{a})$. The conformal map
$h_{f}=\phi_f\circ R_{\boldsymbol{a}}^{-1}: \mathbb D\rightarrow U_{f}(0)$ satisfies that
$h_f(0)=0$ and $h_{f}(\rho(\boldsymbol{a}))=\nu_f$.

% {We recall the following convergence result from \cite[Proposition~4.4]{CWY26}.}

 Before proceeding, we recall the following fact.

\begin{pro} [\cite{CWY26}, Proposition 4.4]  \label{convergence}
 {For} any $f\in \partial_{\rm reg} \mathcal H_d$ and any sequence $(f_n)_n$ in $\mathcal H_d$
such that $f_n\rightarrow f$, the conformal maps $(\phi_{f_n})_n$ converge to $\phi_f$ in
$\mathbb D$.
% \begin{itemize}
% \item the conformal maps
% $(\phi_{f_n})_n$ converges to $\phi_f$ in $\mathbb D$,
% \item the Blaschke products $B_n=\Psi(f_n)$ converges to $\zeta B$ in $\C-{\rm supp}(S)$.
% \end{itemize}
\end{pro}

The following Propositions \ref{reg-map} and \ref{decomposition-mc} are quoted from
\cite[Propositions 9.6 and 9.7]{CWY26}, in which the proofs are omitted. For coherence and
readability, we provide their proofs here.

\begin{pro} \label{reg-map}
Let $f\in \partial_{{\rm reg}} {\mathcal H_d}$, then we have the following:

1. There is a unique $\boldsymbol{a}\in \partial_{{\rm reg}} {\mathfrak B_d}$ such that
$f\in I_{\mathfrak{H}}({\boldsymbol{a}})$.

2. There is a unique conformal map $h_{f}: \mathbb D\rightarrow U_{f}(0)$ with the property:
for any sequence $(f_n)_n$ in $\mathcal H_d$ converging to $f$, the conformal maps
$(h_{f_n})_n$ converge to $h_f$ in $\mathbb D$.

3. The conformal map $h_{f}$ satisfies:
$$
  B_{\boldsymbol{a}}=h_{f}^{-1}\circ f\circ h_{f},
  \ S_{\boldsymbol{a}}=h_f^*(R_f),
$$
where the divisor $R_f \in {\rm Div}_{m}(\partial U_f(0))$ with $m=d-{\rm deg}(f|_{U_f(0)})$ is given by
$$R_f:=\sum_{c\in {\rm Crit}(f)\setminus U_f(0)} ({\rm deg}(f,c)-1)\cdot \sigma_{U_f(0)}(c).$$
\end{pro}

\begin{proof}
By \eqref{union}, the set
$$
 \operatorname{Div}(f):=
 \{\boldsymbol a\in\partial_{\rm reg}\mathfrak B_d:
 f\in I_{\mathfrak H}(\boldsymbol a)\}
$$
is non-empty.  We will show that it is a singleton.

For each $\boldsymbol a\in\operatorname{Div}(f)$,  {let}
$h_{f,\boldsymbol a}=\phi_f\circ R_{\boldsymbol a}^{-1}$.
By Proposition~\ref{convergence} and the continuity of $\rho$,
for any sequence  {$\boldsymbol a_n\in\mathfrak B_d$} with
$\boldsymbol a_n\to\boldsymbol a$   and
$f_n=\mathfrak H(\boldsymbol a_n)\to f$, we have
$h_{f_n}\to h_{f,\boldsymbol a}$ in $\mathbb D$.   
Note that $B_{\boldsymbol{a}_n}\rightarrow B_{\boldsymbol{a}}$ in  $\CC\setminus {\rm supp}(S_{\boldsymbol{a}})$.
Passing to the limit in
$f_n\circ h_{f_n}=h_{f_n}\circ B_{\boldsymbol a_n}$
and analyzing the positions of the limit critical points (as in the proof of \cite[Proposition 4.2]{CWY26}), we obtain
\begin{equation} 	 \label{reg-divisors}
	B_{\boldsymbol a}=h_{f,\boldsymbol a}^{-1}\circ f\circ h_{f,\boldsymbol a}, \ \ 
	S_{\boldsymbol a}=h_{f,\boldsymbol a}^*(R_f).
\end{equation}
	Let $Z_f$ be the zero divisor of $f(z)/z$ in $U_f(0)$.
By the above equalities,
$$
\boldsymbol a
=\sum_{|a_k|<1}1\cdot a_k+S_{\boldsymbol a}
=h_{f,\boldsymbol a}^*(Z_f+R_f)
=\rho(\boldsymbol a)\phi_f^*(Z_f+R_f).
$$
Thus the divisor $\boldsymbol b_f:=\rho(\boldsymbol a)^{-1}\boldsymbol a$
is independent of $\boldsymbol a\in\operatorname{Div}(f)$.   To show that $\operatorname{Div}(f)$ is a singleton, it suffices to show that $\rho(\boldsymbol a)$ or $h_{f,\boldsymbol a}$ is independent of $\boldsymbol a\in\operatorname{Div}(f)$. 

First, we claim that if $1\notin\operatorname{supp}\boldsymbol b_f$,
% (or equivalently,  $\rho(\boldsymbol a)\notin \operatorname{supp}\boldsymbol a$),
 then
\begin{equation}\label{eq:rho-formula}
	\rho(\boldsymbol a)=
	\exp\bigg(-\frac{2i}{d-1}
	\sum_{b\in\boldsymbol b_f}\arg(1-b)\bigg),
\end{equation}
where $\arg(1-b)\in(-\pi/2,\pi/2)$.

  Indeed, for $\boldsymbol e\in\mathfrak B_d$, set
 $\boldsymbol b=\rho(\boldsymbol e)^{-1}\boldsymbol e$. Since
 $B_{\boldsymbol e}(\rho(\boldsymbol e))=\rho(\boldsymbol e)$, we have
 $$1=\prod_{a\in\boldsymbol e}
 \frac{\rho(\boldsymbol e)-a}{1-\overline a\rho(\boldsymbol e)}
 =\rho(\boldsymbol e)^{d-1} \prod_{b\in\boldsymbol b}\frac{1-b}{1-\overline b}
 =\rho(\boldsymbol e)^{d-1}
 \exp\bigg(2i\sum_{b\in\boldsymbol b}\arg(1-b)\bigg),$$
  where $\arg(1-z)$ is the continuous branch in the   half-plane $\{w: {\rm Re}(w)<1\}$ with $\arg(1)=0$. 
  %By the  connectedness of
 %$\mathfrak B_d$, 
 By the continuity of  $\rho: {\mathfrak B_d}\sqcup\partial_{{\rm reg}} {\mathfrak B_d} \rightarrow \partial \mathbb D$  and the normalization $\rho(\boldsymbol 0)=1$, letting $\boldsymbol e\rightarrow \boldsymbol a$,
 we obtain \eqref{eq:rho-formula}, proving the claim.
 
 By the claim we get $\#\operatorname{Div}(f)=1$ in the case $1\notin\operatorname{supp}\boldsymbol b_f$.
 
 	In the general case, choose a periodic external ray $R_f(\theta)$
 landing at a repelling  point say $x\in\partial U_f(0)$. Let $p$
 be the period of $\theta$, $R(z)=e^{2\pi i\theta}z$ and
 $F=R^{-1}\circ f^p\circ R\in\partial_{\rm reg}\mathcal H_{d^p}$.
 Since $R_F(0)$ lands at the repelling fixed point   $R^{-1}(x)\in \partial U_F(0)$,
 we have $1\notin\operatorname{supp}\boldsymbol b_F$
 by \cite[Proposition~4.3(2)]{CWY26}.
 By the case proved above, $h_{F,\boldsymbol a}$ is independent of $\boldsymbol a\in\operatorname{Div}(F)$  and can be denoted by $h_F$. 
  
  For every  $g\in\mathcal H_d$, the map $G=R^{-1}\circ g^p\circ R \in\mathcal H_{d^p}$, we claim 
\begin{equation}\label{eq:iterate-rotation}
 h_{G}=R^{-1}\circ h_g\circ R.
\end{equation}

Indeed, write $g=\mathfrak H(\boldsymbol c)$ and $h=R^{-1}\circ h_g\circ R$.
Since $(d^p-1)\theta=0$ in $\RZ$,
$$
 h^{-1}\circ G\circ h
 =R^{-1}\circ B_{\boldsymbol c}^p\circ R
 \in\mathfrak B_{d^p}.
$$
Thus $(h_G^{-1}\circ h)(z)=uz$ with $u^{d^p-1}=1$. 
Note that $h_G, h$ and $u$  all depend continuously in $g$.
Since \(h_G=h=\mathrm{id}\) when $g(z)=z^d$, by the connectedness of \(\mathcal H_d\), we have \(u\equiv1\). This proves \eqref{eq:iterate-rotation}.

%Let $F=R^{-1}\circ f^p\circ R\in\partial_{\rm reg}\mathcal H_{d^p}$.
%Since $R_F(0)$ lands at a repelling fixed point on $\partial U_F(0)$,

Take a sequence  {$\boldsymbol c_n\in\mathfrak B_d$} with
$\boldsymbol c_n\to\boldsymbol a$   and
$g_n=\mathfrak H(\boldsymbol c_n)\to f$. Applying  
\eqref{eq:iterate-rotation} to the sequence $(g_n)_n$ and letting $n\rightarrow \infty$,  we obtain
$$R^{-1}\circ h_{f,\boldsymbol a}\circ R=h_F. $$
Hence $h_{f,\boldsymbol a}=R\circ h_F\circ R^{-1}$
 is independent of $\boldsymbol a$, and
 $\operatorname{Div}(f)$ is a singleton.

  (1) and (2) follow immediately, and (3) follows from
\eqref{reg-divisors}.
\end{proof}

	\begin{rmk}  \label{char-map-imp-mc}    Let $\boldsymbol{a}=(B_{\boldsymbol{a}}, S_{\boldsymbol{a}})\in  \partial_{{\rm reg}}    \mathfrak{B}_d$ and let $f\in I_{\mathfrak{H}}({\boldsymbol{a}})$.  Let  $h_f$ be  given by 
	Proposition \ref{reg-map}.  By the same proof as \cite[Lemma 5.4]{CWY26},
	if $q\in {\rm supp}(S_{\boldsymbol{a}})$ is $B_{\boldsymbol{a}}$-periodic, then $h_f(q)$ is  a parabolic point of $f$.   
\end{rmk}

\begin{pro} \label{decomposition-mc}
$\partial_{\rm reg}\mathcal H_d$ is an exotic fibre bundle over
$\partial_{\rm reg} {\mathfrak B_d}$. That is
% This implies the following decomposition
\begin{equation} \label{exotic}
  \partial_{\rm reg}\mathcal H_d
  =\bigsqcup_{{\boldsymbol{a}}\in \partial_{\rm reg} {\mathfrak B_d}}
    I_{\mathfrak{H}}({\boldsymbol{a}}),
\end{equation}
and the projection
$$
  {\pii}: \partial_{\rm reg}\mathcal H_d\rightarrow \partial_{\rm reg} {\mathfrak B_d},
  \ f\mapsto {\boldsymbol{a}}
$$
is continuous, where ${\boldsymbol{a}}$ is related to $f$ by
$f\in I_{\mathfrak{H}}({\boldsymbol{a}})$.
\end{pro}

\begin{proof}
The equality \eqref{exotic} follows from Proposition \ref{reg-map} (1).

Let $(f_n)_n$ be a sequence in $\partial_{\rm reg}\mathcal H_d$ converging to
$f\in \partial_{\rm reg}\mathcal H_d$. Since
$\partial {\mathfrak B_d}=\partial{\rm Div}_{d-1}(\overline{\mathbb D})$ is compact, passing
to a subsequence, we assume $(\pii(f_n))_n$ has a limit
$\boldsymbol{a}\in \partial {\mathfrak B_d}$. Since $f\in \partial_{\rm reg}\mathcal H_d$,
we have $\boldsymbol{a}\in \partial_{\rm reg} {\mathfrak B_d}$.

%In the following, we show $f\in I_{\mathfrak{H}}(\boldsymbol{a})$. 
For each $n\geq 1$,
choose $g_n\in \mathcal H_d$ in the $1/n$-neighborhood of $f_n$ such that
$\mathfrak{H}^{-1}(g_n)\in {\mathfrak{N}}_{1/n}(\pii(f_n))$, then
$$g_n\rightarrow f, \ \mathfrak{H}^{-1}(g_n)\rightarrow \boldsymbol{a}.$$
Hence $f\in I_{\mathfrak{H}}(\boldsymbol{a})$, equivalently $\boldsymbol{a}=\pii(f)$, giving
the continuity of $\pii$.
\end{proof}

\providecommand{\Phii}{\texorpdfstring{\Phi}{Phi}}
\section{The continuous mapping $\Phii$}
\label{sec:crit}

To apply dimension theory in the dynamical setting, we need to construct a continuous mapping from a suitable subset of $\partial_{\rm reg}\mathcal H_d$ to some standard topological space.  In this section, we construct such a continuous mapping $\Phii$  and study its properties.

	Fix $d\geq3$. For $f\in\partial_{\rm reg}\mathcal H_d$, let  $\crit(f)$ be  the critical set  of $f$ in $\mathbb C$ and 
	$$
	\nu(f)=\sum_{\substack{c\in\crit(f)\\ f^n(c)\not\to0}}\bigl(\deg(f,c)-1\bigr).
	$$
  It is clear that  $1 \le \nu(f) \le d-2$.

%It is known from \cite{CWY25} that for each $f\in \partial_{\rm reg}\mathcal H$, $f$ has no Siegel disk or Cremer point,  a bounded periodic Fatou component of  $f$ is either $U_f(0)$ or a parabolic Fatou component, $f$. 
%Let $Z(f)$ be the union of all parabolic Fatou components of $f$. 
%$$
%\nu(f) = \sum_{c \in  {C}(f) \cap (J(f) \cup  Z(f))} {\rm deg}(f,c).
%$$

 \begin{lem}\label{uppersemi}  The function \(\nu :  \partial_{\rm reg}\mathcal H_{d} \to \mathbb{N}\) is upper semicontinuous.
 	\end{lem}
 \begin{proof} For each   $f\in \partial_{\rm reg}\mathcal H_{{d}}$,  let $U^\infty_f(0)$ be the union of all iterated  preimages of $U_f(0)$, the Fatou component  containing $0$.  Let  $\mu(f)$ be the number of all critical points of $f$ in   ${U^\infty_f(0)}$,  counted with multiplicity.    By \cite[Proposition 6.1]{D94},  $K(g)\setminus {U^\infty_g(0)}$ is  upper semi-continuous with respect to $g\in \partial_{\rm reg}\mathcal H_{d}$ in the  Hausdorff topology. 
 Hence when $g\in \partial_{\rm reg}\mathcal H_{d}$ is sufficiently close to $f$,  we have $\mu(g)\geq \mu(f)$. It follows that 
 \(\mu :  \partial_{\rm reg}\mathcal H_{d} \to \mathbb{N}\) is lower semicontinuous, and $\nu =d-1-\mu$ is upper semicontinuous.  
 	\end{proof}
 
% \begin{thm} Cusps are dense in $\partial_{\rm reg}\mathcal H$, that is  $\partial_{\rm reg}\mathcal H\subseteq\overline{\C}$.
 %	\end{thm}
% \begin{proof} If it is false, then  $\partial_{\rm reg}\mathcal H\setminus\overline{\C}$ is a non-empty open subset of $\partial_{\rm reg}\mathcal H$.
 %	For any $f\in \partial_{\rm reg}\mathcal H\setminus\overline{\C}$, there is an open neighborhood 
 %	$\U \subseteq \partial_{\rm reg}\mathcal H\setminus\overline{\C}$ of $f$. 
%Since $\nu$   takes  only finitely many values,  it attains its minimum say $m \in [1, d-2]\cap \mathbb N$  in $\U$.  	By Lemma \ref{uppersemi}, there is an open set $\V\subseteq \U$ containing $f$ such that
%$\nu|_{\V}\equiv m$.  By Proposition \ref{dim-lower}, we have
%${\rm dim} (\V)\geq 2d-3$.
 %\end{proof}

% Throughout this section,
 %closures of parameter sets are taken in $\mathcal P_d$.
 
 In what follows,  	let $W\subseteq\partial_{\rm reg}\mathcal H_d$ be a nonempty relatively open set. 
 Since $\nu$ takes only finitely many values, it attains  {its} minimum $m\geq 1$  {on} $W$.
 By Lemma~\ref{uppersemi}, there is an open ball $V {\subseteq\mathcal P_d}$ such that
 $$\emptyset\neq Y:=V\cap\partial\mathcal H_d\subseteq\{f\in W:\nu(f)=m\}.$$
 {The} maps with multiple critical points form an analytic set
 $\Delta=\{f\in\mathcal P_d:f'\text{ has a multiple zero}\}$  of topological dimension $2d-4$.
 By Proposition~\ref{dim-lower}, $\dim  {Y}=2d-3$, {so $Y\setminus\Delta\neq\emptyset$.
 Replacing $V$ by a smaller ball centred at a point of $Y\setminus\Delta$, we may assume
 that $V\subseteq\mathcal P_d\setminus\Delta$ and $\emptyset\neq Y\subseteq W\setminus\Delta$.}
 This allows us to mark the critical points $c_1,\ldots,c_{d-1}$  {holomorphically on} $V$.
 Note that $\deg\bigl(f|_{U_f(0)}\bigr)$  is independent of $f\in Y$. Let 
 $$e=	\deg\bigl(f|_{U_f(0)}\bigr), \ s=d-1-m.$$
 By renumbering, and if necessary, shrinking $V$, we assume  for all $f\in Y$,  
 \begin{itemize}
 	\item $c_1(f), \cdots, c_{e-1}(f)\in U_f(0)$;
 	
 		\item   $c_e(f), \cdots, c_{s}(f)\notin U_f(0)$ and $f^M(c_e(f)), \cdots, f^M(c_{s}(f))\in  U_f(0)$ for some  integer $M\geq 1$.
 	\end{itemize} 
 
 Define a map by  	 
 $$\Phii: 	\begin{cases}  Y \longrightarrow X:=\partial\mathbb D
 	\times\operatorname{Div}_{e-1}(\mathbb D)
 	\times  \operatorname{Div}_{s-e+1}(\mathbb D)\\
  f\mapsto (\lambda_f, D_f,  E_f) \end{cases}$$
where we write $\boldsymbol a=\pii(f)=\sum_{k=1}^{d-1}1\cdot a_k$, 
 $\pii$ is given by Proposition \ref{decomposition-mc},    and 
\begin{equation} \label{ef}
	\lambda_f=\prod_{|a_k|=1}(-a_k),  \ D_f=\sum_{|a_k|<1}1\cdot a_k, \ 
E_f=\sum_{j=e}^{s}1\cdot h_f^{-1}\bigl(f^M(c_j(f))\bigr),
\end{equation}
where $h_f:\mathbb D\to U_f(0)$ is  given by Proposition~\ref{reg-map}.
 {Write $B_f=B_{\pii(f)}$ and $S_f=S_{\pii(f)}$. By \eqref{ef} and
Proposition~\ref{reg-map}(3),}
\begin{equation}\label{eq:blaschke}
  {B_f(z)=\lambda_f z\prod_{a\in D_f}\frac{z-a}{1-\overline a z},
 \qquad \lambda_f=\prod_{a\in S_f}(-a).}
\end{equation}
%Note that $ \pii_1(Y)$ is contained in the space of degree $e$-Blaschke products:
%$$\partial \mathbb D\times \mathfrak{B}_e=\Bigg\{B(z)=\zeta z \prod_{k=1}^{e-1}\frac{z-a_k}{1-\overline{a_k}z}; \ a_1, \cdots, a_{e-1}\in \mathbb D, |\zeta|=1\Bigg\}.$$ 
 
 \begin{lem} \label{continuous}
 	The map $\Phii$ is continuous.
 \end{lem}
\begin{proof}
	The continuity of $Y\ni f\mapsto (\lambda_f, D_f)$ follows from Proposition \ref{decomposition-mc}. 
	
 {Let $f_n\to f$ in $Y$.} For each $n \geq 1$, {take a sequence} $(g_{n,k})_k$
	in $V\cap\mathcal H_d$ converging to $f_n$. By Proposition \ref{reg-map} (2),
	$E_{g_{n,k}}\to E_{f_n}$ as $k\to\infty$,  {where} $E_{g_{n,k}}$ is defined  {as in}
	\eqref{ef}.  Choose $k_n$ such that $g_{n,k_n}$ is $1/n$-close to $f_n$ in $\mathcal P_d$,   and 
	 $E_{g_{n,k_n}}$ is $1/n$-close to  $E_{f_n}$ in the divisor topology.
%	$$
%	  \revtext{\|g_{n,k_n}-f_n\|<1/n,\qquad
%	  \operatorname{dist}(E_{g_{n,k_n}},E_{f_n})<1/n.}
%	$$
	Then $g_{n,k_n}\to f$.  By Proposition \ref{reg-map} (2), $E_{g_{n,k_n}}\to E_f$.  {Hence} $E_{f_n}\to E_f$.
	\end{proof}

 \begin{pro} \label{rigidity}
 %	With the notation of Lemma~\ref{critical}, after shrinking $V$ if necessary, the following
 	%holds. 
 	 Let $T\subseteq Y$ be nonempty, compact and connected.  Assume
 
 (1).  Every $f\in T$ has no parabolic cycle and satisfies
 $$
 {f^n(a)\neq b\qquad
   (n\geq1,\quad a,b\in\crit(f)\cap J(f),\quad a\neq b).}
 $$
 	 	
 	 (2). $\Phii|_T$ is constant.
 	  
 %	   $F|_T$ is constant and that every $f\in T$
 %	has no parabolic cycle and satisfies
 %	$$f^n(a)\neq b \qquad
 	%\bigl(n\geq1,\quad a,b\in\crit(f)\cap J(f),\quad a\neq b\bigr).$$
 	Then $T$ is a singleton.
 \end{pro}

\begin{proof}
Write $B={B_f}$ and $E=E_f$,  both independent of $f\in T$. 
By {\cite[Theorems~1.1, 1.3]{CWY25}} and \cite{RY22}, $f$ has neither Siegel disks nor Cremer points,  $J(f)$ is locally
connected and every bounded Fatou component is a Jordan domain
eventually mapped onto $U_f(0)$.

Let $\tau(\theta)=d\theta$ on $\RZ$ and let $\beta_f:\RZ\to J(f)$
be the landing map of external rays. We have
\begin{equation}\label{card}
 \#\beta_f^{-1}(z)=\prod_{k\geq0}\deg(f,f^k(z)),
 \qquad z\in J(f).
\end{equation}
For wandering points this follows from
\cite[Theorems~1.3 and~1.4(3)]{CWY25}.
Every periodic point in $J(f)$ is repelling  and admits a unique
external ray by stability under perturbation into $\mathcal H_d$.
The preperiodic case follows.

\smallskip
 \textbf{Claim {1}.} \emph{The map $(f,\theta)\mapsto\beta_f(\theta)$
is continuous on $T\times(\RZ)$.}

\smallskip
 \begin{proof}[Proof of {Claim~1}.]
 {Let $f_n\to f$ in $T$, $\theta_n\to\theta$ and assume
$\beta_{f_n}(\theta_n)\to y\neq x:=\beta_f(\theta)$.
By the stability of the basins of $0$ and $\infty$, we obtain $y\in J(f)$.

Write $y=\beta_f(\theta')$. The images under $\beta_f$ of the two
closed arcs joining $\theta$ and $\theta'$ contain simple arcs
$\ell_1,\ell_2$ joining $x$ and $y$, respectively.
By \eqref{card}, $\ell_1\cap\ell_2$ is countable.
Hence two subarcs of $\ell_1,\ell_2$ form a Jordan curve,
necessarily the boundary of a bounded Fatou component $A$
by the fullness of $K(f)$.

\begin{center}
	\normalfont\color{black}%
	\resizebox{\linewidth}{!}{%
		\begin{tikzpicture}[
			font=\fontsize{12}{14}\selectfont, line cap=round, line join=round,
			every node/.style={inner sep=1.8pt,scale=1.10},
			markpoint/.style={circle,fill=black,inner sep=1.43pt},
			main/.style={line width=.98pt},
			lower/.style={main,dash pattern=on 3.55pt off 2.25pt},
			fine/.style={line width=.54pt},
			crosscut/.style={line width=1.52pt},
			pointer/.style={line width=.72pt,-{Stealth[length=5.45pt,width=4.7pt]}},
			toinf/.style={crosscut,-{Stealth[length=5.2pt,width=5pt]}},
			ray/.style={line width=.84pt,postaction={decorate},decoration={markings,
					mark=at position .56 with {\arrow{Stealth[length=4.7pt,width=4.5pt]}}}}
			]
			% The two arcs from x to y and the crosscut of A.
			\begin{scope}[shift={(-7.15,0)}]
				\draw[fine] (-2.07,.967) ellipse (.257 and .203);
				\draw[fine] (-2.17,1.228) ellipse (.080 and .075);
				\draw[fine] (2.08,-.976) ellipse (.220 and .190);
				\draw[fine] (2.16,.912) ellipse (.179 and .156);
				\draw[fine] (-2,-.850) ellipse (.159 and .145);
				\draw[main] (-2.88,.025) .. controls (-2.86,.491) and (-2.526,.76) .. (-2.07,.764)
				.. controls (-1.51,.77) and (-1.4,.339) .. (-1.306,.008)
				.. controls (-1.234,.796) and (-.765,1.338) .. (.016,1.258)
				.. controls (.794,1.179) and (1.277,.7) .. (1.309,-.07)
				.. controls (1.402,.472) and (1.64,.763) .. (2.16,.756)
				.. controls (2.597,.75) and (2.862,.344) .. (2.88,-.025);
				\draw[lower] (-2.88,.025) .. controls (-2.84,-.483) and (-2.539,-.707) .. (-2,-.705)
				.. controls (-1.635,-.703) and (-1.375,-.392) .. (-1.306,.008)
				.. controls (-1.298,-.714) and (-.988,-1.169) .. (-.12,-1.222)
				.. controls (.764,-1.276) and (1.306,-.757) .. (1.309,-.07)
				.. controls (1.386,-.541) and (1.622,-.783) .. (2.08,-.786)
				.. controls (2.561,-.79) and (2.84,-.449) .. (2.88,-.025);
				\draw[crosscut] (.016,1.258) .. controls (.302,.70) and (.203,.36) .. (-.018,0)
				.. controls (-.284,-.432) and (-.343,-.731) .. (-.12,-1.222);
				\draw[toinf] (.016,1.258) .. controls (-.13,1.63) and (-.18,2.05) .. (-.063,2.56);
				\draw[toinf] (-.12,-1.222) .. controls (.025,-1.57) and (.097,-2.06) .. (-.030,-2.56);
				\node[above] at (-.063,2.56) {$\infty$};
				\node[below] at (-.030,-2.56) {$\infty$};
				\foreach \p in {(-1.306,.008),(1.309,-.07),(-2.88,.025),(2.88,-.025),(.016,1.258),(-.12,-1.222)}
				\node[markpoint] at \p {};
				\node[left=2pt] at (-2.88,.025) {$x$};
				\node[right=2pt] at (2.88,-.025) {$y$};
				\node[above right=2.75pt] at (.016,1.258) {$a$};
				\node[below right=3.8pt] at (-.12,-1.222) {$b$};
				\node at (-.684,.035) {$A$};
				\node at (.52,.035) {$\gamma$};
				\node at (-1.32,1.035) {$\ell_1$};
				\node at (-1.32,-1.02) {$\ell_2$};
			\end{scope}
			
			% The top and bottom marks are the unique external angles of a and b.
			\draw[main] (180:1.39) arc (180:0:1.39);
			\draw[lower] (180:1.39) arc (180:360:1.39);
			\foreach \t in {0,90,152,180,270} \node[markpoint] at (\t:1.39) {};
			\draw[line width=.58pt,-{Stealth[length=3.9pt,width=3.6pt]}] (152:1.164) arc (152:180:1.164);
			\node[left=1pt] at (180:1.39) {$\theta$};
			\node[above left=1.6pt] at (152:1.39) {$\theta_n$};
			\node[right=1pt] at (0:1.39) {$\theta'$};
			\node[above=2pt] at (90:1.39) {$\beta_f^{-1}(a)$};
			\node[below=2pt] at (270:1.39) {$\beta_f^{-1}(b)$};
			\draw[pointer] (-2.065,0) -- (-3.525,0) node[midway,above=3pt] {$\beta_f$};
			\draw[pointer] (2.065,0) -- (3.525,0) node[midway,above=3pt] {$\beta_{f_n}$};
			
			% For large n, the landing point lies opposite a fixed neighbourhood of y.
			\begin{scope}[shift={(6.95,0)}]
				\draw[line width=.7pt] (-1.265,.02)
				.. controls (-1.23,.81) and (-.639,1.42) .. (.132,1.292)
				.. controls (.889,1.166) and (1.378,.73) .. (1.361,-.062)
				.. controls (1.342,-.862) and (.698,-1.279) .. (-.065,-1.198)
				.. controls (-.78,-1.122) and (-1.29,-.756) .. (-1.265,.02) -- cycle;
				\draw[crosscut] (.132,1.292) .. controls (.431,.719) and (.302,.42) .. (.081,.038)
				.. controls (-.19,-.431) and (-.268,-.743) .. (-.065,-1.198);
				\draw[toinf] (.132,1.292) .. controls (-.069,1.678) and (-.087,2.081) .. (.028,2.56);
				\draw[toinf] (-.065,-1.198) .. controls (.090,-1.628) and (.137,-2.015) .. (.002,-2.56);
				\node[above] at (.028,2.56) {$\infty$};
				\node[below] at (.002,-2.56) {$\infty$};
				\node[markpoint] at (.132,1.292) {};
				\node[markpoint] at (-.065,-1.198) {};
				\node at (.67,.046) {$\gamma_n$};
				\draw[ray] (-3.12,1.04) .. controls (-2.843,.808) and (-2.606,.56) .. (-2.394,.118);
				\node[markpoint] at (-2.394,.118) {};
				\node[above right=.6pt] at (-3.12,1.04) {$\theta_n$};
				\node[below=4pt] at (-2.42,.118) {$\beta_{f_n}(\theta_n)$};
				\draw[line width=.71pt,dash pattern=on .38pt off 1.95pt] (2.88,-.025) circle[radius=.655];
				\node[markpoint] at (2.88,-.025) {};
				\node[below=1.5pt] at (2.88,-.025) {$y$};
			\end{scope}
		\end{tikzpicture}%
		
	}%
\end{center}

Take $N\geq0$ such that $f^N(A)=U_f(0)$. Choose $a,b$ in the
interiors of the two subarcs, respectively, such that $f^N(a),f^N(b)$
are repelling periodic points outside the forward critical orbits.
The unique external angles of $a,b$ separate $\theta$ and $\theta'$.

Let $\gamma$ be a crosscut of $A$ joining $a,b$ and avoiding
$\crit(f^N)$. By Proposition~\ref{reg-map}(2) and
\cite[Proposition~3.14(1)]{CWY26},
$h_{f_n}\circ h_f^{-1}\to\mathrm{id}$ uniformly on $f^N(\gamma)$.
Since $B_{f_n}=B$, lifting by $f_n^N$ yields crosscuts
$\gamma_n\to\gamma$ joining the pre-repelling continuations of $a,b$.

Thus the Jordan curve formed by $\gamma$, the two external rays
and $\infty$ separates $x,y$ persistently, contradicting
$\theta_n\to\theta$ and $\beta_{f_n}(\theta_n)\to y$.}
This proves {Claim~1}.    
\end{proof}

\smallskip
For $s<j\leq d-1$,  by \eqref{card} and assumption (1),
$\Theta_j(f):=\beta_f^{-1}(c_j(f))$ consists of two  nonperiodic
angles  with the same $\tau$-image. By Claim 1, $\Theta_j(f)$
 depends continuously on $f$. Since periodic angles are dense
and $T$ is connected, we conclude that $\Theta_j(f)\equiv\Theta_j$ is constant.
It follows that the pairing by common landing on each finite set
$\tau^{-n}(\Theta_j)$ is locally constant.  Hence the real lamination\footnote{The real lamination $\lambda_{\mathbb R}(f)$ of a polynomial $f$ whose Julia set is connected and locally connected is the set of pairs of angles $(\alpha, \beta)\in (\RZ)^2$ such that the external rays $R_f(\alpha)$ and $R_f(\beta)$ land at the same point.} satisfies 
\begin{equation}\label{real-same}
 \lambda_{\mathbb R}(f)=\lambda_{\mathbb R}(g),
 \qquad \forall f,g\in T.
\end{equation}

Fix $f_*\in T$.  For $f\in T$,  by \eqref{real-same}, the angle-preserving B\"ottcher conjugacy extends
to a conjugacy $\eta_f:J(f_*)\to J(f)$ with
$\eta_f\circ\beta_{f_*}=\beta_f$.

\smallskip

\smallskip
\textbf{Claim 2.} \emph{Write $\Omega_f=f^{-M}(U_f(0))$. There exists a finite
	partition $T=T_1\sqcup\cdots\sqcup T_N$ such that for any $1\leq i\leq N$
	and any $f,g\in T_i$, there exists a homeomorphism
	$H:\overline{\Omega_f}\to\overline{\Omega_g}$, conformal in $\Omega_f$,
	satisfying}
\[
H|_{\partial\Omega_f}=(\eta_g\circ\eta_f^{-1})|_{\partial\Omega_f},
\qquad H\circ f=g\circ H\quad\text{on }\Omega_f.
\]

\begin{proof}[Proof of Claim 2.]
	\emergencystretch=2em
	The conjugacy $\eta_f$ induces a one-to-one correspondence between the
	bounded Fatou components of $f_*$ and $f$. In particular,
	$\eta_f(\partial U_{f_*}(0))=\partial U_f(0)$. Since the homeomorphism
	$\alpha_f:=h_f^{-1}\circ\eta_f\circ h_{f_*}$ commutes with $B$ on
	$\partial\mathbb D$, the expansion of $B$ implies that there are only
	finitely many possibilities for $\alpha_f$ as $f$ ranges over $T$.
	
	We show that $\alpha_f$ depends continuously on $f$. Let $f_n\to f$ in $T$.
	By finiteness, it suffices to consider the case $\alpha_{f_n}\equiv\alpha$.
	By Claim~1, $\eta_{f_n}\to\eta_f$ uniformly on $J(f_*)$. Hence
	\[
	h_{f_n}=\eta_{f_n}\circ h_{f_*}\circ\alpha^{-1}
	\longrightarrow\eta_f\circ h_{f_*}\circ\alpha^{-1}
	\quad\text{uniformly on }\partial\mathbb D.
	\]
	By the maximum modulus principle, $h_{f_n}$ converges uniformly on
	$\overline{\mathbb D}$. On the other hand, by Proposition~\ref{reg-map}(2)
	and a diagonal argument, $h_{f_n}\to h_f$ in $\mathbb D$.
	Thus $\alpha=\alpha_f$. This implies the continuity of $\alpha_f$ in $f$.
	
	 Since $T$ is connected and
	$\alpha_{f_*}=\mathrm{id}$, we conclude that
	\[
	\eta_f\circ h_{f_*}=h_f
	\quad\text{on }\partial\mathbb D,\qquad f\in T.
	\]
	
	Consider the proper holomorphic map $G_f=h_f^{-1}\circ f^M:\Omega_f\to\mathbb D$.
	By assumption  (2), all its critical values belong to the fixed finite set
	\[
	P=\bigcup_{r=0}^{M-1}B^{-r}
	\Bigl(B^M(\crit_{\mathbb D}(B))\cup\operatorname{supp}E\Bigr).
	\]
	
	For each component $A_{f_*}$ of $\Omega_{f_*}$, let $A_f$ be the corresponding
	component of $\Omega_f$ with $\partial A_f=\eta_f(\partial A_{f_*})$.
	Take a Riemann map $\widetilde\chi_f:A_f\to\mathbb D$.
	Since $\deg(G_f|_{A_f})\leq d^M$ and $P$ is finite, by
	\cite[Corollary~3.2]{EKS11}, the maps $G_f\circ\widetilde\chi_f^{-1}$,
	$f\in T$, belong to only finitely many equivalence classes under
	precomposition by automorphisms of $\mathbb D$. Fix a representative
	of each class. For each $f\in T$, write
	$G_f\circ\widetilde\chi_f^{-1}=F_f\circ\varphi_f$, where $F_f$ is the
	corresponding representative and $\varphi_f\in\operatorname{Aut}(\mathbb D)$.
	Setting $\chi_f=\varphi_f\circ\widetilde\chi_f$, we obtain
	$F_f=G_f\circ\chi_f^{-1}$, with only finitely many possibilities for $F_f$
	as $f$ ranges over $T$.
	
	Since $\eta_f\circ h_{f_*}=h_f$ on $\partial\mathbb D$, we have
	\[
	F_f\circ\chi_f\circ\eta_f
	=G_f\circ\eta_f=G_{f_*}
	\quad\text{on }\partial A_{f_*}.
	\]
	
	Since $F_f|_{\partial\mathbb D}$ is a finite covering, uniqueness of lifts
	implies that there are only finitely many possibilities for
	$\chi_f\circ\eta_f|_{\partial A_{f_*}}$.
		As $\Omega_{f_*}$ has only finitely many components, we obtain a finite
	partition of $T=T_1\sqcup\cdots\sqcup T_N$ according to the pairs
	$\bigl(F_f,\chi_f\circ\eta_f|_{\partial A_{f_*}}\bigr)$ associated with
	all these components.
	
	For $f,g$ in the same $T_i$, define $H|_{\overline{A_f}}=\chi_g^{-1}\circ\chi_f$
	on each corresponding component. By construction, these maps agree with
	$\eta_g\circ\eta_f^{-1}$ on their respective boundaries and hence define
	a homeomorphism $H:\overline{\Omega_f}\to\overline{\Omega_g}$.
	Since $f(\Omega_f)\subseteq\Omega_f$ and $H\circ f=g\circ H$ on
	$\partial\Omega_f$, the maximum modulus principle yields
	$H\circ f=g\circ H$ throughout $\Omega_f$. This proves Claim~2. \end{proof}

\smallskip
 {Now let $f,g\in T_i$ for some $1\leq i\leq N$. By Claim~2,
$\eta_g\circ\eta_f^{-1}$ extends to a conformal conjugacy on $\Omega_f$.}
\prevtext{The} remaining bounded Fatou components contain no critical points,
\prevtext{so} the conjugacy extends conformally by univalent pullbacks.
\prevtext{Together with the B\"ottcher conjugacy at infinity, as in the
proof of \cite[Proposition~5.1]{CWY26},} we obtain a homeomorphism
$h:\mathbb C\to\mathbb C$ conjugating $f$ to $g$, conformal in
the Fatou set and normalized by $h'(\infty)=1$.
\prevtext{By \cite[Theorem~1.2]{CWY25}, $f=g$.} This implies that $T_i$ is a singleton.

\prevtext{Thus $T$ is finite and hence a singleton by connectedness.}
\end{proof}

\begin{pro}\label{prop:dim}
Let $T\subseteq Y$ be  nonempty, connected and compact. If $\partial U_f(0)$
contains no parabolic point for every $f\in T$, then 
$$\dim\Phii(T)\leq 2s=2d-2m-2.$$
%$$
 %\#I_T(g)\leq(e-1)(d-1),\qquad g\in T.
%$$
%Moreover, $\Phii(T)$ has empty interior in $X$ and hence
\end{pro}

\begin{proof}
	Fix $g\in T$.   For each $f\in T$, since both $B_f$ and $B_g$ are hyperbolic Blaschke  products of
	  degree $e\geq 2$, by a theorem of Shub \cite{Sh69},   they are topologically conjugate $\eta\circ B_g=B_f\circ \eta$ on $\partial \mathbb D$  by an orientation-preserving homeomorphism $\eta:\partial \mathbb D\rightarrow \partial \mathbb D$. 
	Let $H(f)$ be the set of all such  conjugacies.  Take a fixed point $a\in  \partial \mathbb D$ of $B_g$. Since each $\eta\in H(f)$ sends $a$ to a fixed point of $B_f$, and for each fixed point $b\in  \partial \mathbb D$ of  $B_f$ there is a unique  $\eta\in H(f)$ with $\eta(a)=b$, we conclude that $\# H(f)=e-1$.

	Since the conjugacies in $H(f)$ vary continuously under perturbations in $T$, the  divisor 
 	$$Y_f:=\sum_{\eta\in H(f)} \eta^* S_f \in {\rm Div}_{(e-1)(d-e)}(\partial \mathbb D)$$
is continuous in $f\in T$.

Since  $\partial U_f(0)$ contains no parabolic point of $f$,  
Proposition~\ref{reg-map}(3) and Remark \ref{char-map-imp-mc} (compare also \cite[Proposition~4.3(2)]{CWY26}) imply that $\operatorname{supp}(S_f)$ contains no $B_f$-periodic point. As   each conjugacy $\eta\in H(f)$ preserves periodic points, we conclude that   $\operatorname{supp}(Y_f)$ contains no $B_g$-periodic point.
By the density of  the $B_g$-periodic points in $\partial \mathbb D$,  we get that
$Y_f\equiv Y_g$ for all $f\in T$.
This implies  that 
\begin{equation} \label{fg-div}
\{\eta^* S_f: \eta\in H(f)\}=\{\eta^* S_g: \eta\in H(g)\}, \forall f\in T.
\end{equation}

For $u\in\partial\mathbb D$, define the rotation $R_u(z):=uz$. 
It is worth observing that
% for some  is an element of $H(f)$ (i.e. $B_f(uz)=uB_g(z)$) if and only if 
\begin{equation} \label{fg}
R_u\in H(f) \Longleftrightarrow    D_f=uD_g,\ \lambda_f=u^{1-e}\lambda_g.
\end{equation}
In this case,
\begin{equation} \label{eq:star}
	\prod_{a\in u^{-1}S_f}(-a)=u^{e-d}\lambda_f=u^{1-d}\lambda_g.
\end{equation}

We claim that $\Phi(T)$ has empty interior in $X$. Otherwise, suppose that for some  $g\in T$, its image $\Phi(g)=(\lambda_g, D_g,  E_g)$ is an interior point of $\Phi(T)$, then there is an arc $\gamma\subseteq \partial \mathbb D$ of positive length containing $1$ such that 
$$\Gamma:=\{(u^{1-e}\lambda_g,uD_g,uE_g): u\in \gamma\}\subseteq \Phi(T).$$
For each $u\in \gamma$, there is  an $f\in \Phi^{-1}(\Gamma)\cap T$  such that 
$$\Phi(f)=(u^{1-e}\lambda_g,uD_g,uE_g).$$
 By \eqref{fg},  
$R_u\in H(f)$.  By \eqref{fg-div}, 
$R_u^* S_f=u^{-1}S_f\in \{\eta^* S_g: \eta\in H(g)\}$, which is a finite set of  cardinality $\leq e-1$. 
Comparing the cardinalities of the value sets on the two sides of \eqref{eq:star} as 
 $u$ ranges over $\gamma$ yields a contradiction.

Thus $\Phii(T)$ has empty interior in the $(2s+1)$-dimensional
manifold $X$.  By  Theorem \ref{thm:dim-interior}, 
$$
\dim\Phii(T)\leq\dim X-1=2s=2d-2m-2. 
$$
The proof is now complete.
\end{proof}

\medskip
\noindent\textbf{Remark.}
The dimension bound is sharp. There are examples in which $T$ is homeomorphic to a closed ball in
$\mathbb C^s$, $\Phii|_T$ is injective and
$$
 \dim T=\dim\Phii(T)=2s=2d-2m-2=\dim X-1.
$$

\section{Density of a typical boundary stratum}
\label{sec:density}
 
	Let $\mathcal Z=\{f\in\partial_{\rm reg}\mathcal H_d:\nu(f)=1\}$.  It is clear that $\mathcal Z$ is an open subset of $\partial_{\rm reg}\mathcal H_d$. In this section, we show the density of $\mathcal Z$ in $\partial_{\rm reg}\mathcal H_d$.

\begin{thm}\label{thm:Z}$
	\partial_{\rm reg}\mathcal H_d\subseteq\overline{\mathcal Z}.$
\end{thm}

\begin{proof}   Assume $W:=\partial_{\rm reg}\mathcal H_d\setminus\overline{\mathcal Z}\neq \emptyset$.  Note that  $W$ is an open subset of  $\partial_{\rm reg}\mathcal H_d$.   Take $V,Y$ as in Section~\ref{sec:crit}.
	  Then $m\geq2$ and $s=d-1-m\leq d-3$.
	
  Write $U_f=U_f(0)$. For $1\leq j\leq s$, let
	$r_j(f)=\min\{n\geq0:f^n(c_j(f))\in U_f\}$.
	By the kernel convergence of attracting basins
	\cite[Lemma~3.7]{CWY26}, each $r_j$ is upper semicontinuous.
	Shrinking $V$ about a point of $Y$ at which $\sum_{j=1}^s r_j$
	attains its minimum, we may assume that each $r_j$ is constant on $Y$.
	
	Let $\tau(\theta)=d\theta$ on $\RZ$.  By \cite[Theorem~1.1]{CWY25}, the Julia set $J(f)$ is locally connected for $f\in \partial_{\rm reg}\mathcal H_d$.  Hence the landing map  $\beta_f:\RZ\to J(f)$
 of external rays is well-defined and 
  continuous.  Note that $\partial U_f$ is a Jordan curve \cite{RY22}.   By the density and stability of repelling
	periodic points on $\partial U_f$ (see
	\cite[Lemma~3.9]{CWY26} and
	\cite[Proposition~8.5]{DH}), shrinking $V$ further, we may choose
	$m+1$ periodic angles $\theta_1,\ldots,\theta_{m+1}$ such that,
	for every $f\in Y$, the corresponding external rays land at repelling
	periodic points on $\partial U_f$ belonging to distinct cycles.
	
	Take an open ball $Q\subseteq V$ meeting $Y$. By
	Proposition~\ref{dim-lower},
	$\dim(\overline Q\cap Y)=2d-3$. By the Cantor-manifold theorem
	(see Definition~\ref{def:dim-cantor-manifold}
	and Theorem~\ref{thm:dim-cantor-manifold}), there exists a compact
	connected set $T\subseteq\overline Q\cap Y$ such that $\dim T=2d-3$
	and, for every closed subset $F\subseteq T$,
	\begin{equation}\label{eq:cantor-manifold}
		\dim F\leq2d-5\quad\Longrightarrow\quad
		T\setminus F\text{ is connected}.
	\end{equation}
	
	Fix $\theta\in\{\theta_1,\ldots,\theta_{m+1}\}$ and write
	$p_f=\beta_f(\theta)$. For each $k\geq1$, let
	$$
	F_k(\theta)=\{f\in T:f^j(c_i(f))=p_f
	\text{ for some }1\leq j\leq k,\ s<i\leq d-1\}.
	$$
	
	\smallskip
  \textbf{Claim 1.} \emph{$\dim F_k(\theta)\leq2d-5$.}
	
	\smallskip
	For each $f\in F_k(\theta)$, at least one critical point lies in $J(f)$.
	If $f$ has a parabolic cycle, then $n_{AC}\leq d-2$ and $n_P\geq1$.
	Otherwise, by \cite[Theorem~1.3]{CWY25}, every bounded Fatou component
	is eventually mapped onto $U_f$, so $n_{AC}\leq s\leq d-3$.
	By Proposition~\ref{dim},
	$\dim_{\mathbb C}T(f)=n_{AC}-n_P\leq d-3$.
	
	Suppose that $F_k(\theta)$ contains a complex submanifold $M$ of
	dimension $d-2$. By \cite[Theorem~7.1]{McS}, there exists a nonempty
	relatively open set $M^{\rm qc}\subseteq M$ such that any two maps in $M^{\rm qc}$ are
	quasiconformally conjugate. Fix $f\in M^{\rm qc}$. As in the proof of
	Theorem~\ref{regular}, we have
	$$
	d-2=\dim_{\mathbb C}M^{\rm qc}\leq\dim_{\mathbb C}T(f)\leq d-3,
	$$
	a contradiction.
	
	Extend $p_f$ holomorphically to $V$ and let
	$P(f)=\prod_{i=s+1}^{d-1}\prod_{j=1}^k(f^j(c_i(f))-p_f)$.
	Then $F_k(\theta)=T\cap\{P=0\}$. 
	Since $P$ has no zeros in $V\cap\mathcal H_d$, it is not identically zero.
	Hence each equation $f^j(c_i(f))=p_f$ defines an analytic   hypersurface say $A_{ij}$  in $V$ of complex dimension $d-2$. Note that the regular part of $A_{ij}$ is open and dense in $A_{ij}$ \cite[pp. 18]{Ch89}.
  By the preceding argument, 
	its intersection with $F_k(\theta)$ has empty interior in the  
	hypersurface $A_{ij}$. Exhausting each hypersurface by compact subsets and
	applying Theorems~\ref{thm:dim-interior} and~\ref{thm:dim-closed-sum}, we obtain
	$\dim F_k(\theta)\leq2(d-2)-1=2d-5$. This proves the claim.
	
	\smallskip
 \textbf{Claim 2.} \emph{The partition of $\tau^{-k}(\theta)$
		induced by the components of $f^{-k}(U_f)$ is independent of
		$f\in T\setminus F_k(\theta)$.}
	
	\smallskip
	By stability of external rays landing at repelling periodic points
	under perturbation into $\mathcal H_d$, there is a unique external
	ray landing at $p_f$. For $f\in T\setminus F_k(\theta)$, $p_f$ is
	not a critical value of $f^k$. Thus the external rays with angles
	in $\tau^{-k}(\theta)$ land at the $d^k$ distinct preimages of $p_f$
	under $f^k$, each admitting a unique external ray. Since $U_f$ is a
	Jordan domain and $f^k$ is locally univalent at each such preimage,
	each belongs to the boundary of precisely one component of $f^{-k}(U_f)$.
	
	For $a,b\in\tau^{-k}(\theta)$, write $a\sim_f b$ if $\beta_f(a),\beta_f(b)$
	lie on the boundary of the same component $A$ of $f^{-k}(U_f)$.
	
	Suppose that $a\sim_f b$. By \cite[Lemmas~3.7 and~3.9]{CWY26} and
	their proofs, we may choose a sufficiently short arc in $U_f$ landing
	at $p_f$ that persists under small perturbations. Lift this arc by
	the two local inverse branches of $f^k$ taking $p_f$ to $\beta_f(a)$
	and $\beta_f(b)$, respectively, and join the interior endpoints of
	the lifts by a compact arc in $A$. By kernel convergence and stability
	of external rays \cite[Proposition~8.5]{DH}, this connection persists
	under small perturbations. Hence $a\sim_g b$ for all
	$g\in T\setminus F_k(\theta)$ sufficiently close to $f$.
	
	On the other hand, let $b_l(f)$ denote the number of components of
	$f^{-l}(U_f)$. By the Riemann--Hurwitz formula,
	$$
	b_0(f)=1,\qquad
	b_{l+1}(f)=d\,b_l(f)-\#\{1\leq j\leq s:r_j\leq l+1\}.
	$$
	Hence $b_k(f)$ is independent of $f$. Since the boundary of each
	component contains a preimage of $p_f$ under $f^k$, the equivalence
	relation $\sim_f$ has precisely $b_k(f)$ equivalence classes.
	Thus the partition is locally constant.
	
	By Claim~1 and \eqref{eq:cantor-manifold}, $T\setminus F_k(\theta)$
	is connected, so the partition is constant. This proves the claim.
	
	\smallskip
 \textbf{Claim 3.} \emph{Every map in $T$ satisfies
		condition~(1) of Proposition~\ref{rigidity}.}
	
	\smallskip
	
	Note that if $f$ has a parabolic point  $a$, then $f^n-{\rm id}$ and $(f^n)'-1$ have a common zero $a$ for some integer $n\geq 1$; if 
	$f^n(a)=b$ for some $n\geq1$ and $a,b\in\crit(f)$, then $a$ is a common zero of $f'$ and $f'\circ f^n$. Thus, the maps that do not satisfy condition~(1) of Proposition~\ref{rigidity}    lie in the
	countable union of analytic hypersurfaces given by
	\begin{equation}\label{res}
	\operatorname{Res}(f^n-{\rm id}, (f^n)'-1)=0,\quad  \operatorname{Res}(f',  f'\circ f^n)=0,\qquad n\geq1,
\end{equation}
where $\operatorname{Res}(p,q)$ is the resultant of the two polynomials $p$ and $q$.
	Neither of the coefficient equations in \eqref{res} is  identically zero, as can be seen by considering
	$z^d$ and $z^d+az$ with $0<a<1$, respectively. 
	Hence each analytic hypersurface defined by \eqref{res}  has complex dimension $d-2$. By the countable sum theorem(Theorem~\ref{thm:dim-closed-sum}),  the union $\mathcal R$ of all these analytic hypersurfaces has dimension 
	$\dim \mathcal R=2\dim_{\mathbb C} \mathcal R=2d-4$.
	
	By Claim~1 and the countable sum theorem again, the set  $$\mathcal A:=\mathcal R  \cup \bigcup_{i=1}^{m+1}\bigcup_{k\geq1}F_k(\theta_i)$$  has dimension $2d-4$. 
	Since $\dim T=2d-3> \dim \mathcal A$, we conclude that $T\setminus  \mathcal A\neq \emptyset$. This enables us to find an $f_*\in T\setminus\mathcal A$
	satisfying condition~(1) of Proposition~\ref{rigidity}.
	
	Fix $g\in T$. The $m$ critical orbits of $g$ that do not converge to
	$0$ meet at most $m$ of the chosen cycles. Thus there exists
	$\theta\in\{\theta_1,\ldots,\theta_{m+1}\}$ such that
	$\beta_g(\theta)\notin\bigcup_{n\geq1}g^n(\crit(g))$. By Claim~2,
	\begin{equation}\label{eq:preimage-partitions}
		a\sim_{f_*}b\quad\Longleftrightarrow\quad a\sim_g b,
		\qquad a,b\in\tau^{-k}(\theta),\quad k\geq1.
	\end{equation}

	Suppose that $g$ fails to satisfy condition~(1) of
	Proposition~\ref{rigidity}. If $g$ has a parabolic Fatou component $D$,
	take three external rays landing at three distinct points of $\partial D$.
	Otherwise, there exist distinct $c,c'\in\crit(g)\cap J(g)$ and $n\geq1$
	such that $g^n(c)=c'$. Since
	$\#\beta_g^{-1}(c)\geq\deg(g^{n+1},c)\geq4$, we may take three external
	rays landing at $c$.
	
	In either case, by \eqref{card} and the choice of $f_*$, we have
	$\#\beta_{f_*}^{-1}(z)\leq2$ for every $z\in J(f_*)$. Hence among
	the three external angles there exist two angles $u,v$ such that
	$\beta_{f_*}(u)\neq\beta_{f_*}(v)$.
	
	\begin{center}
		\normalfont\color{black}%
		\newcommand{\claimThreeMark}[3]{\fill (#1) circle[radius=1.5pt];\node[#2] at (#1) {$#3$};}%
		\newcommand{\claimThreeDot}[1]{\fill (#1) circle[radius=1.5pt];}%
		\resizebox{\linewidth}{!}{%
			\begin{tikzpicture}[
				font=\fontsize{12}{14}\selectfont,line cap=round,line join=round,
				every node/.style={inner sep=2pt},
				main/.style={line width=.98pt},
				lower/.style={line width=.98pt,dash pattern=on 3.55pt off 2.25pt},
				body/.style={line width=.72pt},
				fine/.style={line width=.53pt},
				sep/.style={line width=1.48pt},
				pointer/.style={line width=.72pt,-{Stealth[length=5.45pt,width=4.7pt]}},
				toinf/.style={sep,-{Stealth[length=5.2pt,width=5pt]}},
				ray/.style={line width=.85pt,postaction={decorate},decoration={markings,mark=at position .5 with {\arrow{Stealth[length=4.6pt,width=4.4pt]}}}}
				]
				% The two arcs in the dynamical plane of f_*.
				\begin{scope}[shift={(-6.91,0)}]
					\draw[fine] (-2.07,.967) ellipse (.257 and .203);
					\draw[fine] (-2.17,1.228) ellipse (.080 and .075);
					\draw[fine] (2.08,-.976) ellipse (.220 and .190);
					\draw[fine] (2.16,.912) ellipse (.179 and .156);
					\draw[fine] (-2,-.850) ellipse (.159 and .145);
					\draw[main] (-2.88,.025) .. controls (-2.86,.491) and (-2.526,.76) .. (-2.07,.764)
					.. controls (-1.51,.77) and (-1.4,.339) .. (-1.306,.008)
					.. controls (-1.234,.796) and (-.765,1.338) .. (.016,1.258)
					.. controls (.794,1.179) and (1.277,.7) .. (1.309,-.07)
					.. controls (1.402,.472) and (1.64,.763) .. (2.16,.756)
					.. controls (2.597,.75) and (2.862,.344) .. (2.88,-.025);
					\draw[lower] (-2.88,.025) .. controls (-2.84,-.483) and (-2.539,-.707) .. (-2,-.705)
					.. controls (-1.635,-.703) and (-1.375,-.392) .. (-1.306,.008)
					.. controls (-1.298,-.714) and (-.988,-1.169) .. (-.12,-1.222)
					.. controls (.764,-1.276) and (1.306,-.757) .. (1.309,-.07)
					.. controls (1.386,-.541) and (1.622,-.783) .. (2.08,-.786)
					.. controls (2.561,-.79) and (2.84,-.449) .. (2.88,-.025);
					\claimThreeDot{-1.306,.008}\claimThreeDot{1.309,-.07}
					\claimThreeMark{.016,1.258}{above=1.3pt}{\beta_{f_*}(a)}
					\claimThreeMark{-.12,-1.222}{below=1.3pt}{\beta_{f_*}(b)}
					\claimThreeDot{-2.88,.025}\node at (-3.165,-.935) {$\beta_{f_*}(u)$};
					\claimThreeDot{2.88,-.025}\node at (3.165,-.935) {$\beta_{f_*}(v)$};
					\node at (-.02,0) {$A$};
					\node at (-1.32,1.035) {$\ell_1$};
					\node at (-1.325,-1.02) {$\ell_2$};
				\end{scope}
				
				% The four angles and the two landing maps.
				\draw[main] (180:1.36) arc(180:0:1.36);
				\draw[lower] (180:1.36) arc(180:360:1.36);
				\claimThreeMark{-1.36,0}{left=1pt}{u}
				\claimThreeMark{1.36,0}{right=1pt}{v}
				\claimThreeMark{0,1.36}{above=1pt}{a}
				\claimThreeMark{0,-1.36}{below=1pt}{b}
				\node at (0,.794) {$I_1$};
				\node at (0,-.817) {$I_2$};
				\draw[pointer] (-1.98,0) -- (-3.57,0) node[midway,above=3pt] {$\beta_{f_*}$};
				\draw[pointer] (1.98,0) -- (3.57,0) node[midway,above=3pt] {$\beta_g$};
				\node at (-2.769,-.411) {$a\sim_{f_*} b$};
				\node at (2.769,-.411) {$a\sim_g b$};
				
				% The crosscut and the two separating rays for g.
				\begin{scope}[shift={(6.80,0)}]
					\draw[body] (-1.256,.07) .. controls (-1.245,.704) and (-.717,1.26) .. (.016,1.166)
					.. controls (.793,1.068) and (1.216,.803) .. (1.292,.11)
					.. controls (1.38,-.716) and (.495,-1.226) .. (-.15,-1.165)
					.. controls (-.815,-1.102) and (-1.279,-.698) .. (-1.256,.07) --cycle;
					\draw[sep] (.016,1.166) .. controls (.296,.65) and (.236,.406) .. (-.015,.000)
					.. controls (-.226,-.341) and (-.382,-.571) .. (-.15,-1.165);
					\draw[toinf] (.016,1.166) .. controls (-.131,1.637) and (-.192,1.87) .. (-.065,2.408);
					\draw[toinf] (-.15,-1.165) .. controls (-.092,-1.54) and (.06,-1.845) .. (-.02,-2.408);
					\claimThreeDot{.016,1.166}\claimThreeDot{-.15,-1.165}
					\node[above=.1pt] at (-.065,2.408) {$\infty$};
					\node[below=.1pt] at (-.02,-2.408) {$\infty$};
					\node at (-.639,.021) {$A'$};
					\node at (.46,.001) {$\gamma$};
					\node[right=1pt] at (-.032,1.833) {$R_g(a)$};
					\node[right=1pt] at (.062,-1.783) {$R_g(b)$};
					\draw[ray] (-2.89,.92) .. controls (-2.582,.72) and (-2.348,.45) .. (-2.075,.15);
					\draw[ray] (2.89,.92) .. controls (2.581,.702) and (2.347,.43) .. (2.075,.15);
					\claimThreeMark{-2.075,.15}{below=3pt}{\beta_g(u)}
					\claimThreeMark{2.075,.15}{below=3pt}{\beta_g(v)}
				\end{scope}
			\end{tikzpicture}%
		}%
	\end{center}

	Let $I_1,I_2$ be the two closed arcs of $\RZ$ joining $u$ and $v$.
	As in the proof of Proposition~\ref{rigidity}, $\beta_{f_*}(I_1)$ and
	$\beta_{f_*}(I_2)$ contain simple arcs $\ell_1,\ell_2$ joining
	$\beta_{f_*}(u)$ and $\beta_{f_*}(v)$, respectively.
	By \eqref{card}, $\ell_1\cap\ell_2$ is countable. Hence two subarcs
	of $\ell_1,\ell_2$ form a Jordan curve, necessarily the boundary of a
	bounded Fatou component $A$ by the fullness of $K(f_*)$.
	
	Take $N\geq0$ such that $f_*^N(A)=U_{f_*}$. Since
	$f_*|_{\partial U_{f_*}}$ is topologically conjugate to $z\mapsto z^e$
	and $f_*^N:\partial A\to\partial U_{f_*}$ is a covering map
	between Jordan curves, for all sufficiently large $k$,
	the interior of each of the two subarcs contains a preimage of
	$\beta_{f_*}(\theta)$ under $f_*^k$. Denote their unique external
	angles by $a,b$, respectively. Then
	$$
	a\in\operatorname{int}I_1,\qquad b\in\operatorname{int}I_2,\qquad
	a\sim_{f_*}b.
	$$
	
	By \eqref{eq:preimage-partitions}, $a\sim_g b$. Let $\gamma$ be a
	crosscut of the corresponding component $A'$ of $g^{-k}(U_g)$ joining
	$\beta_g(a)$ and $\beta_g(b)$. Since $a,b$ separate $u,v$ and each of
	$\beta_g(a),\beta_g(b)$ admits a unique external ray, the Jordan curve
	$\Gamma$ formed by $\gamma$, the external rays $R_g(a),R_g(b)$ and
	$\infty$ separates $\beta_g(u)$ and $\beta_g(v)$.
	
	However, in the first case, $\beta_g(u),\beta_g(v)\in\partial D$,
	whereas $D$ is connected and $D\cap\Gamma=\varnothing$. In the
	second case, $\beta_g(u)=\beta_g(v)=c$. Both cases yield a
	contradiction. This proves the claim.
	
	Finally, by Proposition~\ref{rigidity}, each fibre of $\Phii|_T$
	is compact and totally disconnected, hence zero-dimensional by
	Theorem~\ref{thm:dim-disconnected}. By Lemma~\ref{continuous}
	and Theorem~\ref{thm:dim-lowering},
	we obtain
	$$
	2d-3=\dim T\leq\dim\Phii(T)\leq\dim X=2s+1\leq2d-5,
	$$
	a contradiction. Thus
	$\partial_{\rm reg}\mathcal H_d\subseteq\overline{\mathcal Z}$.
\end{proof}

\section{Proof of the main theorem}\label{proof-main}

In  this section, we show
\begin{thm}\label{thm:cusps}
 $\partial_{\rm reg}\mathcal H_d\subseteq\overline{\C}.$
\end{thm}

 Theorem \ref{cusp-main} follows immediately from Theorems \ref{thm:cusps} and \ref{regular}.
 
 \begin{proof}[Proof of Theorem \ref{thm:cusps}]  Assume $W:=\partial_{\rm reg}\mathcal H_d\setminus\overline{\C}\neq \emptyset$.  Note that  $W$ is an open subset of  $\partial_{\rm reg}\mathcal H_d$.   Take $V,Y$ as in Section~\ref{sec:crit}.
 		By {Theorem~\ref{thm:Z}}, $Y\cap\mathcal Z\neq {\varnothing}$. Since $\nu|_Y=m$, we have
 	$m=1$, $s=d-2$ and $Y\subseteq W\cap\mathcal Z$.
 	
 	We claim that  $$
  {\dim Y\leq2d-4.}
 	$$
 	
 		For each $f\in Y$, $c_{d-1}(f)$ is the only finite critical point not attracted to $0$.
 	If $f$ has a parabolic cycle, its immediate basin contains $c_{d-1}(f)$. Thus all finite
 	critical points lie in the Fatou set and $f$ is a cusp, a contradiction. Hence $f$ has
 	no parabolic cycle  {and} $\crit(f)\cap J(f)=\{c_{d-1}(f)\}$. 
 	
 	Let $K\subseteq Y$ be a nonempty compact set  {and $C$ a component of $K$}. By
  {Proposition~\ref{rigidity}}, each {fibre} of  {$\Phii|_C$} is compact and totally disconnected,
 	hence zero-dimensional by  {Theorem~\ref{thm:dim-disconnected}}.
 	
 	Applying  Theorem~\ref{thm:dim-lowering} to the
 	closed surjection   $\Phii|_C:C\to\Phii(C)$, together with Proposition~\ref{prop:dim},  yields
 	$$\dim C\leq\dim\Phii(C)\leq2s=2d-4.$$
   By Corollary~\ref{cor:dim-component},
 	$$\dim K=\sup\{\dim C:C\text{ is a component of }K\}\leq2d-4.$$
 	
   Finally, since $Y$ is $\sigma$-compact, the countable sum theorem (Theorem~\ref{thm:dim-closed-sum})  yields $\dim Y\leq2d-4$. This proves the claim.

However,  this contradicts Proposition~\ref{dim-lower}, which gives $\dim
 	Y=2d-3$.
 		\end{proof}

%\noindent \revtext{Together with Theorem~\ref{regular}, this yields $\partial\mathcal
%	H_d=\overline{\C}$, completing the proof of Theorem~\ref{cusp-main}.}

  \appendix
  \section{Dimension Theory}\label{app:dimension}
  
  \newtheorem{dimexamples}[thm]{Examples}
  \newtheorem{dimnotation}[thm]{Notation}
  % amsart supplies the outer parentheses of the theorem note.
  \newcommand{\DimNote}[2]{#1)\space(#2}
  
  Throughout this appendix, $X$ and $Y$ are separable metric spaces,
  i.e., metric spaces with a countable dense subset. For a subset $A$ of
  $X$, let $\operatorname{int}_X A$ and $\partial_X A$ denote its interior
  and boundary in $X$, respectively.
  
 The following is a collection of the facts used in this paper.
  
%  \begin{de}[\DimNote{Order of a family}{\cite[Definition~1.6.6]{E78}}]
  %	\label{def:dim-order}
  %	The \emph{order} of a family $\mathcal U$ of subsets of $X$, denoted by
  %	$\operatorname{ord}\mathcal U$, is the supremum of all $n\in\mathbb N$
  	%for which some $n+1$ distinct members of $\mathcal U$ have nonempty
  	%intersection. If no such $n$ exists, we set $\operatorname{ord}\mathcal U=-1$.
  	
  	%A cover $\mathcal V$ of $X$ \emph{refines} a cover $\mathcal U$ of $X$
  	%if each member of $\mathcal V$ is contained in some member of $\mathcal U$.
%  \end{de}
  
 % \begin{de}[\DimNote{Lebesgue covering dimension}{\cite[Definition~1.6.7]{E78}}]
  %	\label{def:dim-covering}
  
  %\end{de}
  
 % We call $\dim X$ the \emph{topological dimension} or \emph{Lebesgue
  %	covering dimension} of $X$. We say that $X$ is \emph{zero-dimensional}
  %if $\dim X=0$.
  
  \begin{thm}[{\cite[Theorem~1.1.2]{E78}}]\label{thm:dim-subspace}
  	If $A\subseteq X$, then $\dim A\leq\dim X$.
  \end{thm}
  
  \begin{pro}[{\cite[Proposition~1.2.2]{E78}}]\label{prop:dim-zero-subspace}
  	Every nonempty subspace of a zero-dimensional space is zero-dimensional.
  \end{pro}
  
  \begin{thm}[{\cite[Theorem~1.8.2]{E78}}]\label{thm:dim-euclidean}
  	For every integer $n\geq1$,  we have $\dim\mathbb R^n=n$.
  \end{thm}

  \begin{de}[\DimNote{Small inductive dimension}{\cite[Definition~1.1.1]{E78}}]
  	\label{def:dim-inductive}
  	The \emph{small inductive dimension} $\operatorname{ind}X$ is defined
  	recursively as follows.
  	\begin{enumerate}
  		\item $\operatorname{ind}X=-1$ if and only if $X=\varnothing$.
  		\item For $n\in\mathbb N$, we write $\operatorname{ind}X\leq n$ if for
  		every $x\in X$ and every open neighbourhood $V$ of $x$, there exists an
  		open set $U$ such that $x\in U\subseteq V$ and
  		$\operatorname{ind}(\partial_X U)\leq n-1$.
  		\item For $X\neq\varnothing$, let $\operatorname{ind}X$ be the least
  		such $n$, or $+\infty$ if no such $n$ exists.
  	\end{enumerate}
  \end{de}
  
  \begin{thm}[{\cite[Theorem~1.7.7]{E78}}]\label{thm:dim-coincidence}
  	For every separable metric space $X$, we have $\operatorname{ind}X=\dim X$.
  \end{thm}
  
  \begin{pro}[{\cite[Proposition~1.2.1]{E78}}]\label{prop:dim-clopen}
  	A nonempty space $X$ is zero-dimensional if and only if for every
  	$x\in X$ and every open neighbourhood $V$ of $x$, there exists a clopen
  	set $U$ such that $x\in U\subseteq V$.
  \end{pro}
  
  \begin{samepage}
  	\begin{dimexamples}[{\cite[Examples~1.2.5]{E78}}]\label{ex:dim-zero}
  		\leavevmode
  		\begin{enumerate}
  			\item If $0<\#X<\#\mathbb R$, then $\dim X=0$. In particular, every
  			nonempty finite or countably infinite metric space is zero-dimensional.
  			\item A nonempty subset of $\mathbb R$ is zero-dimensional if and only
  			if it contains no nondegenerate interval.
  		\end{enumerate}
  	\end{dimexamples}
  \end{samepage}
  
  \begin{de}[\DimNote{Total disconnectedness}{\cite[Definition~1.4.1]{E78}}]
  	\label{def:dim-totally-disconnected}
  	A space $X$ is \emph{totally disconnected} if for any two distinct
  	points $x,y\in X$, there exists a clopen set $U\subseteq X$ such that
  	$x\in U$ and $y\notin U$.
  \end{de}
  
  \begin{de}[\DimNote{Hereditary disconnectedness}{\cite[Definition~1.4.2]{E78}}]
  	\label{def:dim-hereditarily-disconnected}
  	A space $X$ is \emph{hereditarily disconnected} if every nonempty
  	connected subset of $X$ is a singleton.
  \end{de}
  
  \begin{thm}[{\cite[Theorem~1.4.5]{E78}}]\label{thm:dim-disconnected}
  	Let $X$ be a nonempty locally compact space. The following are equivalent.
  	\begin{enumerate}
  		\item $\dim X=0$.
  		\item $X$ is totally disconnected.
  		\item $X$ is hereditarily disconnected.
  		\item Every nonempty compact connected subset of $X$ is a singleton.
  	\end{enumerate}
  \end{thm}
  
  \begin{cor}[{\cite[Corollary~1.9.9]{E78}}]\label{cor:dim-component}
  	If $X$ is a compact metric space with $\dim X=n\in\mathbb N$, then $X$
  	has a component $C$ with $\dim C=n$.
  \end{cor}
  
  \begin{thm}[{\cite[Theorem~1.5.3]{E78}}]\label{thm:dim-closed-sum}
  	Let $n\in\mathbb N$. If $X=\bigcup_{i\geq1}F_i$, where each $F_i$ is
  	closed in $X$ and $\dim F_i\leq n$, then $\dim X\leq n$.
  \end{thm}
  
  \begin{cor}[{\cite[Corollary~1.5.4]{E78}}]\label{cor:dim-fsigma-sum}
  	Let $n\in\mathbb N$. If $X=\bigcup_{i\geq1}A_i$, where each $A_i$ is
  	an $F_\sigma$-set in $X$ (a countable union of closed subsets of $X$)
  	and $\dim A_i\leq n$, then $\dim X\leq n$.
  \end{cor}
  
  \begin{thm}[{\cite[Theorem~1.3.6]{E78}}]\label{thm:dim-zero-product}
  	Let $\{X_i\}_{i\in I}$ be a nonempty, at most countable family of
  	nonempty spaces. The product $\prod_{i\in I}X_i$ with the product
  	topology is zero-dimensional if and only if every $X_i$ is zero-dimensional.
  \end{thm}
  
  \begin{de}[\DimNote{Partition}{\cite[Definition~1.1.3]{E78}}]
  	\label{def:dim-partition}
  	Let $L\subseteq X$ and let $A,B$ be disjoint subsets of $X$. We call
  	$L$ a \emph{partition} between $A$ and $B$ in $X$ if there exist disjoint
  	open sets $U,V\subseteq X$ such that
  	\[
  	A\subseteq U,\qquad B\subseteq V,\qquad X\setminus L=U\sqcup V.
  	\]
  \end{de}

  \begin{thm}[{\cite[Theorem~1.12.4]{E78}}]\label{thm:dim-lowering}
  	Let $f:X\to Y$ be a continuous closed map between separable metric spaces.
  	If there exists $k\in\mathbb N$ such that $\dim f^{-1}(y)\leq k$ for
  	every $y\in Y$, then $\dim X\leq\dim Y+k$.
  \end{thm}

  \begin{de}[\DimNote{Cantor-manifold}{\cite[Definition~1.9.5]{E78}}]
  	\label{def:dim-cantor-manifold}
  	Let $n$ be a positive integer. A compact metric space $X$ of dimension
  	$n$ is called an \emph{$n$-dimensional Cantor-manifold} if
  	$X\setminus F$ is connected for every closed subset $F\subseteq X$
  	with $\dim F\leq n-2$.
  \end{de}
  
  \begin{thm}[\DimNote{Cantor-manifold theorem}{\cite[Theorem~1.9.8]{E78}}]
  	\label{thm:dim-cantor-manifold}
  	For every positive integer $n$, each compact metric space of dimension
  	$n$ contains an $n$-dimensional Cantor-manifold.
  \end{thm}
   
 \vspace{5pt}
 \noindent\textbf{Use of AI.}
 In preparation of the paper, the authors first {proved} the reduction theorem (Theorem \ref{regular}) using a dimension argument. After that, the authors realized that once the density of cusps fails,  combining dynamical rigidity with a dimension argument applied to suitable open subsets of $\partial \mathcal H_d$  that avoid cusps might also yield a contradiction.  The authors  proposed a proof strategy and  began fruitful discussions with ChatGPT-6.2.     ChatGPT was also used to assist with language editing, LaTeX preparation, notation checks, literature searches, illustrations, and the optimization of mathematical arguments. The authors
 take full responsibility for the correctness, readability and integrity of the manuscript.

\bibliographystyle{alpha}
% \bibliography{references}

% Expose References in the editor outline and suppress the automatic amsart heading.
\section*{References}
\begingroup
\makeatletter
\let\@bibtitlestyle\@empty
\makeatother

\endgroup

\end{document}